\documentclass[11pt]{article}
\usepackage{xr-hyper}
\usepackage{amsfonts, amsmath, amsthm, amssymb, bbm, dsfont, enumitem, mathrsfs, hyperref, xcolor}
\usepackage[margin=1in]{geometry}
\usepackage{aliascnt}
\usepackage[capitalize,noabbrev]{cleveref}

\hypersetup{
  colorlinks   = true, %Colours links instead of ugly boxes
  urlcolor     = blue, %Colour for external hyperlinks
  linkcolor    = blue, %Colour of internal links
  citecolor   = red %Colour of citations
}

\counterwithin{equation}{section}
\theoremstyle{plain}
\newtheorem{theorem}{Theorem}
\newtheorem{lemma}{Lemma}[section]
\newaliascnt{proposition}{lemma}
\newtheorem{proposition}[proposition]{Proposition}
\aliascntresetthe{proposition}
\newaliascnt{corollary}{lemma}
\newtheorem{corollary}[corollary]{Corollary}
\aliascntresetthe{corollary}
\newaliascnt{conjecture}{lemma}
\newtheorem{conjecture}[conjecture]{Conjecture}
\aliascntresetthe{conjecture}
\newaliascnt{question}{lemma}
\newtheorem{question}[question]{Question}
\aliascntresetthe{question}
\newaliascnt{claim}{lemma}
\newtheorem{claim}[claim]{Claim}
\aliascntresetthe{claim}
\newtheorem{condenv}{Condition}

\newaliascnt{definition}{lemma}
\newtheorem{definition}[definition]{Definition}
\aliascntresetthe{definition}

\theoremstyle{definition}

\crefname{condenv}{Condition}{Conditions}
\newaliascnt{example}{lemma}
\newtheorem{example}[example]{Example}
\aliascntresetthe{example}
\newaliascnt{fact}{lemma}
\newtheorem{fact}[fact]{Fact}
\aliascntresetthe{fact}
\crefname{fact}{Fact}{Facts}
\newaliascnt{problem}{lemma}
\newtheorem{problem}[problem]{Problem}
\aliascntresetthe{problem}
\crefname{problem}{Problem}{Problems}

\newtheoremstyle{myremark}
    {\topsep}
    {\topsep}
    {\rm}
    {}
    {\bf}
    {.}
    {.5em}
    {}

\theoremstyle{myremark}
\newaliascnt{remark}{lemma}
\newtheorem{remark}[remark]{Remark}
\aliascntresetthe{remark}

\def\E{\mathop{\mathbb{E}}}

\def\N{\mathbb{N}}

\def\P{\mathbb{P}}

\def\R{\mathbb{R}}

\def\eps{\varepsilon}

\def\0{\mathbf{0}}

\def\Unif{\operatorname{Unif}}

\def\TV{\mathrm{TV}}

\def\Pois{\operatorname{Pois}}
\def\Bern{\operatorname{Bern}}

\def\BP{\mathrm{BP}}
\def\dist{\operatorname{dist}}

\def\oh{\overline h}
\def\uh{\underline h}
\def\ent{{\sf e}}

\def\cE{\mathcal{E}}
\DeclareMathOperator*{\plim}{p-lim}

\def\cuP{\mathscr{P}}

\def\opsi{\overline\psi}
\def\root{{o}}

\newcommand{\mc}[1]{\mathcal{#1}}

\newcommand{\norm}[1]{\left\lVert#1\right\rVert}
\newcommand{\abs}[1]{\left\lvert#1\right\rvert}
\newcommand{\set}[1]{\left\{#1\right\}}
\newcommand{\paren}[1]{\left(#1\right)}
\newcommand{\bracket}[1]{\left[#1\right]}
\newcommand{\1}[1]{1_{\left\{#1\right\}}}

\def\rI{\operatorname{I}}
\def\Ball{{\sf B}}
\def\dBall{\partial{\sf B}}

\def\DTC{{\rm DTC}}

\ifdefined\theorem\else
\theoremstyle{plain}
\newtheorem{theorem}{Theorem}[section]
\newtheorem{lemma}[theorem]{Lemma}
\newtheorem{proposition}[theorem]{Proposition}

\newtheorem{fact}[theorem]{Fact}
\crefname{fact}{Fact}{Facts}

\theoremstyle{definition}
\newtheorem{definition}[theorem]{Definition}

\crefname{problem}{Problem}{Problems}

\newtheorem{remark}{Remark}[section]
\fi

\newcommand{\fr}{\frac}
\newcommand{\lt}{\left}
\newcommand{\rt}{\right}
\newcommand{\bbE}{\mathbb{E}}
\newcommand{\bbP}{\mathbb{P}}
\newcommand{\bbR}{\mathbb{R}}
\newcommand{\cG}{\mathcal{G}}
\newcommand{\cI}{\mathcal{I}}
\newcommand{\cK}{\mathcal{K}}
\newcommand{\sB}{\mathscr{B}}
\newcommand{\sG}{\mathscr{G}}
\newcommand{\sP}{\mathscr{P}}
\newcommand{\bone}{\boldsymbol{1}}
\newcommand{\vone}{\boldsymbol{1}}
\newcommand{\hmu}{\widehat{\mu}}
\newcommand{\de}{\mathsf{d}}

\newcommand{\free}{\mathsf{free}}
\newcommand{\known}{\mathsf{known}}
\newcommand{\bayes}{\mathsf{bayes}}
\newcommand{\treeroot}{o}

\title{Point-to-set correlations and masked diffusions}
\author{Brice Huang\thanks{Department of Statistics, Stanford University}
 \and Rupert Li\thanks{Department of Mathematics, Stanford University}
 \and Andrea Montanari${}^{*,\dagger}$}

\date{\today}

\begin{document}

\maketitle

\begin{abstract} 
Masked diffusions generate a vector $x=(x_1, \dots, x_N)$ from a 
target probability distribution by a sequential sampling procedure.
At each step, a new coordinate $x_{i}$ is sampled (unmasked)
using a model of the marginal conditional
distribution of $x_i$ given the previously unmasked coordinates.
Memory and computational constraints have motivated the development of
finite-window models, whereby the conditional marginal of $x_i$ is
approximated by a function of the 
unmasked coordinates within a suitably defined neighborhood of $i$.

Which probability distributions can be generated by such a finite-window process?
We consider a point-to-set correlation function that naturally quantifies the amount
of information neglected by the finite-window model, and was studied in the past in statistical
physics and probability theory. For a class of graphical models on sparse random graphs,
we prove that the decay of this correlation  characterizes in a sharp way the 
success of the generative method. We contrast this notion of correlation with others that appear in the machine learning literature.
\end{abstract}

\section{Introduction and main results}

\subsection{Background}

Diffusion models are the state-of-the-art approach for 
modeling and sampling
complex high dimensional distributions, especially 
when we have access to the
target distribution only through a finite number of observed samples; see 
\cite{sohl2015deep,song2019generative,ho2020denoising,song2021score} for early work, and 
\cite{montanari2023sampling,lai2025principles} for reviews.
At their core, diffusion models represent the
sampling procedure as the composition of a sequence of simpler operations.
Each operation implements a step of the diffusion process.

The fundamental question we address in this paper is:
\begin{quote}
\emph{Which output distributions can be represented by diffusion models
under a bound on the complexity of the individual steps?}
\end{quote}
We formalize this general question within the
simplest possible context:
discrete masked diffusions. We impose a complexity 
constraint on the individual steps of the process
by assuming finite-window models for the marginal probabilities. 

Consider the problem of generating length-$N$ vectors $x=(x_1, \dots, x_N)\in[q]^N$ with entries in
a finite alphabet $[q] = \{1, \dots, q\}$, according to the target probability distribution 
$\mu = (\mu(x))_{x\in[q]^N}$. We assume that a notion of distance
$d(i,j)$, $i,j\in [N]$ is given between elements of the index set $[N]$. 
This is often the case in generative-AI applications. 
For instance, in text generation, $x$ is a text, 
the symbols $x_i$ are tokens (words or subwords), and $d(i,j) = |i-j|$ is the distance 
between the tokens $i$ and $j$ along the text. In image generation, $x_i$ are pixels, $x$ is an image, and $d(i,j)$ 
can be the Euclidean distance between the pixels $i$ and $j$. 

Masked diffusions choose a permutation $i(1), \dots, i(N)$ of the indices and sequentially sample (`unmask') coordinate $x_{i(k)}$ from (a suitable approximation of) 
the marginal conditional probability $\mu_{i(k)|S_{k-1}}$ of
$x_{i(k)}$ given the previously sampled coordinates $x_{S_{k-1}} = (x_{i(1)}, \dots, x_{i(k-1)})$.
We write $S_{k-1} := \{i(1), \dots, i(k-1)\}$ for the set of indices sampled
prior to step $k$.

Sampling from the exact conditional marginals
$\mu_{i(k)|S_{k-1}}$ obviously yields
a vector from the target distribution $x\sim \mu$. However, in practice, a neural model is used to 
approximate $\mu_{i(k)|S_{k-1}}$: in particular, 
it must be possible to evaluate this
approximation with limited computational resources.
In order to formalize this constraint, we replace the 
idealized procedure by the following finite-window model:
\begin{align}
x_{i(k)} \sim \mu_{i(k)|S_{k-1}(\ell)}(\, \cdot\, \mid x_{S_{k-1}(\ell)})\, ,\;\;\;\;\;
S_{k-1}(\ell) := S_{k-1} \cap \Ball(i(k), \ell), \label{eq:window_kernel}
\end{align}
where $\Ball(i, \ell) = \{j\in [N] : d(i,j) \leq \ell\}$ is the ball of radius $\ell$ around $i$.
In other words, the denoiser makes use of unmasked coordinates within a window of radius $\ell$ around the 
next coordinate to be sampled $i(k)$.
We write $\hmu^{(\ell)}$ for the resulting output law.

Within generative AI, finite-window diffusions have been proposed and studied by 
several authors, especially in conjunction with transformer-based models, as a device
to overcome the $O(N^2)$ complexity of the attention mechanism. Among early contributions, 
\cite{luong2015effective} proposes a finite-window attention mechanism for machine translation,
\cite{beltagy2020longformer} combines finite-window attention with a small 
number of tokens that attend to all the inputs, \cite{child2019sparse} 
used local attention mechanisms in two or more dimensions (e.g., for image generation).
Recent implementations include \cite{jiang2023mistral,hassani2025generalized,zhang2025sliding}.

We can now restate the general question above in a more precise form:
\begin{quote}
\emph{How does the use of a bounded window $\ell=O(1)$ limit the ability to sample from the target 
$\mu$ using masked diffusions, as $N\to\infty$?}
\end{quote}

Before giving an overview of our results, we point out that insights from the finite-window model
are likely to be relevant to other types of computationally-constrained diffusion models. 
Even if the conditional probability model does not have---strictly speaking---a finite-window 
structure, it might still be approximated or effectively dominated by a finite-window one.
We defer further investigation of this point to future work.

\subsection{Main results}
\label{subsec:results}

Intuitively, a finite-window model will approximate the target $\mu$ well if 
$\mu$ does not have long-range dependencies. As an elementary example, if
$\mu$ is a product measure, i.e. (here and below $\cuP(\Omega)$ is the space of probability measures on 
$\Omega$):
\begin{align}
    \mu = \mu_1\times \mu_2\times \cdots\times\mu_N\, ,\qquad\text{where}\qquad \mu_i\in \cuP([q])\, ,
\end{align}
then the finite-window process will sample correctly 
from $\mu$, as soon as $\ell>0$ (because $\mu_{i(k)|S_{k-1}(\ell)} = \mu_{i(k)}=\mu_{i(k)|S_{k-1}}$,
i.e., the conditional marginal is independent of the conditioning).
At the other extreme, if $q=2$ and 
\begin{align}
\mu = \frac12 \delta_{(1,\dots, 1)} + \frac12 \delta_{(2,\dots,2)}\, ,
\end{align}
then the finite window process will fail if $i(1)\notin\Ball(i(2),\ell)$.
Indeed in this case, the first two sampled values 
will disagree with positive probability, while they have to 
be equal under $\mu$.

While these simple examples are suggestive, it is unclear
what is the precise measure of correlation decay that is relevant for
the finite-window process. 
In this paper we propose to quantify correlation decay 
via the following point-to-set correlation:
\begin{align}
\rI_N(\ell,t;\mu) := \frac{1}{N}\sum_{i=1}^N 
I(X_i;X_{\Ball(i,\ell-1)^c}|X_{S(t)\cap \Ball(i,\ell-1)})\, .\label{eq:graph_correlation}
\end{align}
Here $X=(X_1,\ldots,X_N)\sim\mu$, and $S(t)\subseteq [N]$ is a set such that $\P(i\in S(t)) =t$ 
independently across indices $i\in [N]$. It is understood that the conditioning includes
the realization of the set $S(t)$ itself, even if this is not noted explicitly.
Further, $I(X;Y|Z)$ denotes the 
conditional mutual information between random variables $X$ and $Y$ given $Z$,
which for discrete random variables is defined by
\begin{equation*}
\begin{split}
I(X;Y|Z) :\!&= \sum_{x,y,z} P_{X,Y,Z}(x,y,z) 
\log \frac{P_{X,Y|Z}(x,y|z)}{P_{X|Z}(x|z)P_{Y|Z}(y|z)} \\ &= H(X|Z) + H(Y|Z) - H(X,Y|Z).
\end{split}
\end{equation*}
We say that a sequence of measures $\mu_N$,
indexed by $N$, has the
\emph{non-reconstruction with pinning property} (or also 
\emph{point-to-set correlation decay property}) if 
$\rI_N(\ell,t;\mu_N)\to 0$ uniformly in $N$ for all $t\in[0,1]$.
More explicitly, this means that $\rI_N(\ell,t;\mu_N)\le J_t(\ell)$ for some function $J_t(\ell)$ that does not depend 
on $N$ such that $J_t(\ell)\to 0$ as $\ell\to \infty$, for all $t\in[0,1]$.

In words,  the point-to-set correlation decay property amounts to assuming that, for large $\ell$,
the variable $X_i$ for $i$ a uniformly random index, cannot be estimated significantly better
using the information $X_{\Ball(i,\ell-1)^c}$ than using only the unmasked $X_{S(t)\cap\Ball(i,\ell-1)}$. This is % strictly % BH: ?
related to the so-called 
`tree reconstruction problem' in probability theory 
\cite{evans2000broadcasting,mossel2003information,mezard2006reconstruction} 
and its graph generalizations \cite{gerschenfeld2007reconstruction}; see \cref{sec:Further}.

We expect that, in many interesting settings, the finite-window
process will approximate the target $\mu$ correctly if and only if 
$\mu$ has the point-to-set correlation property. As stated below, 
the positive direction of this implication (correlation decay implies success of finite-window
masked diffusions) is very general.
\begin{proposition}\label{prop:GeneralUB}
For a permutation $\sigma$ of $[N]$, let $\hmu_\sigma^{(\ell)}$ denote the output law of the window-$\ell$ 
masked diffusion with sampling order $i(k)=\sigma(k)$.
Assume that $\sup_N\rI_N(\ell,t;\mu_N)\le J_t(\ell)$
where $\limsup_{\ell\to\infty}J_t(\ell)\le\eps_0$, for all $t\in[0,1]$.

Then there exists a constant $C_q>0$ depending uniquely on $q$ such that, for every
$\eps>\eps_0\log(C_q/\eps_0)$ there exists $\ell_0=\ell_0(\eps)<\infty$
  such that for all $\ell\geq\ell_0$, the window-$\ell$ masked diffusion 
  generates samples with distribution $\hmu_\sigma^{(\ell)}$ such 
  that 
  \begin{align*}
    \limsup_{N\to\infty}\frac1N\E_\sigma D(\mu\|\hmu_\sigma^{(\ell)})\le \eps,
  \end{align*}
where $\sigma$ is uniformly distributed over the permutations of $[N]$.

In particular, if $\mu$ satisfies point-to-set correlation decay, then 
the above holds for every $\eps>0$.
\end{proposition}

In order to get a more precise picture (and prove the converse implication)
we study a class of Gibbs measures (graphical models) on random graphs.
Let $\psi:[q]^2\to[0,1]$ be a symmetric function, not identically zero, 
whose (normalized) row sums $\opsi:=\sum_{y\in[q]}\psi(x,y)/q$ do not depend on $x\in[q]$.
For a graph $G=(V,E)$, we consider the Gibbs measure:
\begin{align}\label{eq:FirstMuG}
 \mu_G(x) = \frac{1}{Z_G}\prod_{\set{u,v}\in E}\psi(x_u,x_v), \qquad\text{for}\qquad x\in[q]^V, \qquad Z_G = \sum_{x\in[q]^V}\prod_{\set{u,v}\in E}\psi(x_u,x_v), 
\end{align}
defined whenever $Z_G>0$.
Our setup and a subset of our results allow hard constraints, i.e.  $\psi(x,y)=0$
for certain pairs $x,y\in[q]$. A prominent example is the one of proper $q$-colorings
$\psi(x,y)=\1{x\neq y}$.
We take $G\sim\mc G\paren{N,\gamma/N}$ to be an 
Erd\H os--R\'enyi random graph with edge density parameter 
$\gamma>0$, and write $\mu=\mu_G$.
Here $d$ is graph distance. By vertex exchangeability and invariance of KL divergence under relabeling, the conditional law of $D(\mu_G\Vert\hmu_\sigma^{(\ell)})$ given $Z_G>0$ is the same for every deterministic order $\sigma$. Henceforth we take $\sigma=\mathrm{id}$ and write $\hmu^{(\ell)}:=\hmu_{\mathrm{id}}^{(\ell)}$.

We assume that $Z_G$ concentrates around its expectation in the sense that,
letting $\E$ denote expectation over the random graph $G$,
\[
    \E[Z_G^2]\le e^{o(N)}\E[Z_G]^2.
\]
(In fact, a slightly
stronger assumption is required; 
see \cref{condition:second_moment}.)
While not all choices of $\psi$ will satisfy this assumption,
it can be checked for a rich class of interesting examples.

Within this setting,
the point-to-set correlation has a well defined limit in probability as
$N\to\infty$, which is defined in terms of a Gibbs measure on a tree.
Namely, let $T$ be a Galton-Watson tree with Poisson$(\gamma)$ offspring distribution,
rooted at $\treeroot$, and let $T_{\ell}$ be its truncation to vertices at distance
at most $\ell$ from the root. Thus $T_0=\{\treeroot\}$ and $T_{\ell}\subseteq T_{\ell+1}$.
Denote by $\mu_{T_{\ell}}$ the Gibbs measure \eqref{eq:FirstMuG}, with $G$ replaced
by $T_{\ell}$, namely
\begin{align}
\mu_{T_{\ell}}(x) = \frac{1}{Z_{T_{\ell}}}
\prod_{(i,j)\in E(T_{\ell})} \psi(x_i,x_j)\, .\label{eq:TreeGibbs}
\end{align}
Let $V_{\ell}=V(T_{\ell})$ be the vertex set of $T_{\ell}$ and, for $\ell\geq1$,
let $D_{\ell}=V_{\ell}\setminus V_{\ell-1}$ be its level-$\ell$ boundary.
We then define
\begin{align}\label{eq:tree_correlation}
\rI_{\infty}(\ell,t) := \E I(X_\root;X_{D_{\ell}}|X_{S(t)\cap V_{\ell-1}})\, ,\;\;\;\;
X\sim\mu_{T_{\ell}}\, .
\end{align}
Here $S(t)$ pins each vertex independently with probability $t$, including the root,
and the expectation averages over the tree and the pins.

Our next result establishes that, for the Gibbs measures \eqref{eq:FirstMuG},
point-to-set correlation decay (and hence, success of finite-window 
diffusions) is controlled by the behavior of the tree quantity 
$\rI_{\infty}(\ell,t)$.
\begin{theorem}[Correlation decay implies diffusion success]
  \label{thm:success}
  Assume that \cref{condition:second_moment} (second moment bound) 
  holds for the Gibbs measure of Eq.~\eqref{eq:FirstMuG}.
  Then, for any $\ell\ge 1$, $t\in [0,1]$
  \begin{align}
  \plim_{N\to\infty}\rI_N(\ell,t;\mu) = \rI_{\infty}(\ell,t)\, .
  \end{align}
  As a consequence, if 
  $\lim_{\ell\to\infty}\rI_{\infty}(\ell,t) = 0$ for every $t\in[0,1]$,
  then for any $\eps>0$ there exists $\ell_0=\ell_0(\eps)<\infty$
  such that for all $\ell\geq\ell_0$, the window-$\ell$ masked diffusion 
  generates samples with distribution $\hmu^{(\ell)}$ such 
  that 
  \begin{align*}
    \limsup_{N\to\infty}\frac1N \E_G\bracket{\1{Z_G>0}D(\mu\|\hmu^{(\ell)})}\le \eps.
  \end{align*}
  \end{theorem}

  The second result establishes a converse. 
 The finite-window process fails to sample approximately from $\mu$ if the point-to-set 
  correlation does not decay.
  \begin{theorem}[No correlation decay implies diffusion failure]
    \label{thm:failure}
  Assume that \cref{condition:second_moment} holds, that $\psi(x,y)>0$ for all $x,y\in[q]$,
  and further that $\langle v,\psi v\rangle<0$ strictly for all nonzero
  $v\in\mathbb{R}^q$ with $\langle v,\vone\rangle=0$.
  If there is a non-empty interval $(t_0-\eps,t_0+\eps)$
  and a constant $I_0>0$
  such that  $\lim_{\ell\to\infty}\rI_{\infty}(\ell,t) \ge  
  I_0>0$ for every $t\in(t_0-\eps,t_0+\eps)\subseteq(0,1)$, then window-$\ell$ masked diffusion 
  fails, in the sense that there exists
  $c_0>0$ such that for all $\ell\geq0$,
   \begin{align*}
    \liminf_{N\to\infty} \frac1N \E D(\mu\|\hmu^{(\ell)})\ge c_0.
  \end{align*}
\end{theorem}

\begin{remark}\label{rmk:entropy}
  While the bound $D(\mu\|\hmu^{(\ell)}) = o(N)$, as $\ell\to\infty$ sufficiently slowly, of \cref{thm:success} is rather weak, 
  it is nevertheless highly non-trivial.
Consider as an example the case of proper colorings,
i.e. $\psi(x,y)=\1{x\neq y}$. In that case, it follows from
a second moment argument \cite{achlioptas2005two,ours-coloring} that
for $q$ larger than an absolute constant
  and $\gamma<2(q-1)\log(q-1)$, there exists $F_0(\gamma)>0$ such that
\begin{align*}
  \frac1N\log Z_G\geq F_0(\gamma)-\eta \, .
\end{align*}
with probability $1-o(1)$ for all $\eta>0$. 

Hence, a sampler 
achieving $D(\mu\Vert\hmu^{(\ell)})=o(N)$ captures $1-o(1)$ of the entropy, in the sense that
  \[ \E_{x\sim\mu}\log\frac{1}{\hmu^{(\ell)}(x)}
   =  (1+o(1))H(\mu), \]
  so on average the algorithm produces each typical configuration with probability $e^{-(1+o(1))H(\mu)}$, the optimal exponential rate.
\end{remark} 

\subsection{Related literature}
\label{sec:Further}
   
The literature on the fundamental computational limitations to generative 
sampling is rapidly growing. 

Several groups have investigated the effect of imposing an upper bound $K$ on the number
of forward passes of the model computing the conditional marginals
$\mu_{i|S}$ \cite{reeves2025information,li2025convergence,chen2026optimal,lavenant2025error,chen2026parallelism,dmitriev2026provably}.
This can be achieved by partitioning the 
coordinate indices in $K$ sets: $[N]=\cup_{a=1}^KR_a$.  
In each step $a\in\{1,\dots, K\}$, the coordinates $(x_i: i\in R_a)$ 
are sampled independently from the marginals $\mu_{i|S_{a-1}}$, where 
$S_b:=\cup_{c=1}^b R_c$. In other words, the joint conditional distribution 
$\mu_{R_a|S_{a-1}}$ is replaced by the product 
distribution $\mu_{i_1|S_{a-1}}\times\cdots\times \mu_{i_{N_a}|S_{a-1}}$, where 
$R_a=\{i_1,\dots,i_{N_{a}}\}$.

It is intuitively clear that sampling can be parallelized if the $X_i$'s are weakly dependent.
In particular \cite{chen2026optimal} proves that accurate sampling can be achieved with $K\le C\cdot\DTC(\mu)$
samples, for a constant $C$, where the \emph{dual total correlation} $\DTC(\mu)$ is defined by
\begin{align}
    \DTC(\mu) = H(X)-\sum_{i=1}^NH(X_i|X_{-i})\,,
\end{align}
where $X:=(X_1,\dots, X_N)\sim \mu$, and $X_{-i}:=(X_1,\dots,X_{i-1},X_{i+1},\dots, X_N)$. 

Note however that, for a number of cases, $\DTC(\mu)$ is of order $N$.
 This can be deduced from the inequality 
\begin{align}
    \DTC(\mu) =\sum_{i=1}^{N-1}I(X_i;X_{i+1}^N|X_{1}^{i-1})
    \ge \sum_{i=1}^{N-1}I(X_i;X_{i+1}|X_{1}^{i-1}) \,.
\end{align}
For instance, if $X_1,\dots,X_N$ form a nontrivial Markov chain with strictly positive transition rates,
it is easy to see that $I(X_i;X_{i+1}|X_{1}^{i-1})\ge \min_{x}I(X_i;X_{i+1}|X_{i-1}=x)\ge c>0$. 

It is important to mention that there are techniques, based on `speculative decoding,'
that allow to sample from any distribution $\mu$ on $[q]^N$ using $O(N^{1/2}(\log N)^c)$ 
forward passes of the model \cite{anari2024parallel,anari2026parallel}.

As already discussed in \cref{subsec:results}, when $G$ is a sparse random graph, and $\mu_G$
has the form of Eq.~\eqref{eq:FirstMuG}, the limit $\rI_{\infty}(\ell,0) = \plim_{N\to\infty}\rI_N(\ell,0;\mu)$
is the mutual information between the root and level $\ell$ vertices on a tree.
The correlation decay condition $\lim_{\ell\to\infty}\rI_{\infty}(\ell,0) =0$
amounts to the fact that the root cannot be reconstructed better than random 
by observing vertices at level $\ell$.
As the strength of interactions, or the average graph degree, crosses a threshold,
this correlation decay condition stops to hold. This `reconstruction'
phase transition has been studied by several authors, see e.g. 
\cite{evans2000broadcasting,mossel2001reconstruction,mossel2003information,
sly2009reconstruction,sly2009reconstruction_b}.
 
For models on random graphs, the phase transition in the 
decay of point-to-set correlations was identified with the so-called `shattering'
phase transition. In the regime in which there is no
point-to-set correlation decay, 
the geometry of the Gibbs measure $\mu$ is believed to change, and to
shatter into exponentially many components \cite{mezard2006reconstruction,krzakala2007gibbs}.
This has connections to the physics of glassy systems 
\cite{montanari2006rigorous,berthier2011theoretical,cammarota2012ideal}. 
Sufficient conditions for identifying the tree and graph reconstruction
thresholds where given in \cite{gerschenfeld2007reconstruction},
and applied more broadly in \cite{montanari2011reconstruction}.

Sampling from Gibbs measures on sparse random graphs using finite-window masked diffusions 
was studied in \cite{montanari2007solving,ghio2024sampling,bhatt2026generating}, which considered the problem of
sampling solutions of random $k$-SAT formulas. These works
argued that finite masked diffusions succeed 
with high probability if and only if 
$\lim_{\ell\to\infty}\rI_{\infty}(\ell,t)=0$ for all $t\in[0,1]$.
The present work contributes to put on firmer grounds this picture.
The same scenario was established for fully connected spin glass models
in  \cite{elalaoui2023sampling,huang2024sampling}. 

In the forthcoming paper \cite{ours-coloring}, we will apply the results of the 
present work to the problem of sampling from the antiferromagnetic Potts
model on sparse random graphs.

\subsection{Organization of the paper}
In the next section, we outline the proofs of \cref{thm:success}
and \cref{thm:failure}, and give the complete proof of \cref{prop:GeneralUB} (which is rather straightforward).
\cref{sec:Prelim} introduces some basic facts concerning the model \eqref{eq:FirstMuG}.
\cref{sec:proof_success} proves \cref{thm:success} and
\cref{sec:proof_failure} proves \cref{thm:failure},
with preliminary material in \cref{sec:PrelimFailure}. 
The proof of \cref{thm:failure} makes crucial use of a technical result, 
that is stated as \cref{t:reconstruction-implies-free-suboptimal} below. The proof of
the latter result is deferred to Section \ref{sec:reconstruction-implies-free-suboptimal}.

\section{Proof outlines and technical contributions}

\subsection{Notations}
Given a finite set $S$, we let $\rho_{0,S}=\Unif([q]^{S})$ 
be the uniform measure on $[q]^S$. With an abuse of notation, 
$\rho_{0,k}= \rho_{0,[k]}$.
For a random variable (or random vector)  $X$, we denote by $P_X$ the law of $X$.

Given a graph $G=(V,E)$, and a subset of vertices $U\subseteq V$, we let $G[U]$ denote the subgraph 
of $G$ induced by $U$. 

The Shannon entropy of a random variable (or random vector) $X$ is denoted by $H(X)$,
the conditional entropy by $H(X|Y)$. Whenever the probability measure under which 
the entropy is computed is not clear from the context, we will write in subscript,
e.g. $H_\mu(X)$ for the entropy of $X$ under the measure $\mu$.
If $\nu\in\sP([q])$, we denote by $\ent(\nu)=-\sum_{x\in[q]}\nu(x)\log\nu(x)$ the entropy of 
a random variable with distribution $\nu$.

\subsection{Proof of Proposition \ref{prop:GeneralUB}}

The proof of Proposition \ref{prop:GeneralUB} is rather straightforward,
and holds under the only assumption of a random ordering $\sigma$ of the coordinates
$X_1,\ldots,X_N$.

The relative entropy chain rule gives
\begin{equation}\begin{aligned}\label{eq:KL_chain_rule}
    D(\mu\Vert\hmu^{(\ell)})
    &=\sum_{i=1}^N \big\{H_\mu(X_i\mid X_{S_{i-1}(\ell)})-H_\mu(X_i|X_{[i-1]})\big\}.
\end{aligned}\end{equation}

Fix $N$ and a sampling order $\sigma$, and write
\[
    S_{k-1}^\sigma=\{\sigma(1),\ldots,\sigma(k-1)\}
    \qquad\text{and}\qquad R_k^\sigma=S_{k-1}^\sigma\cap\Ball(\sigma(k),\ell).
\]
We have $\mu\ll\hmu_\sigma^{(\ell)}$, and the KL chain rule gives
\begin{align*}
    D(\mu\Vert\hmu_\sigma^{(\ell)})
    &=\sum_{k=1}^N\bracket{
        H_\mu\paren{X_{\sigma(k)}\middle|X_{R_k^\sigma}}
        -H_\mu\paren{X_{\sigma(k)}\middle|X_{S_{k-1}^\sigma}}}\\
    &=\sum_{k=1}^N I_\mu\paren{X_{\sigma(k)};
        X_{S_{k-1}^\sigma\setminus R_k^\sigma}\middle|X_{R_k^\sigma}}.
\end{align*}
Give the coordinates independent uniform priorities $U_1,\ldots,U_N\in[0,1]$. Their increasing order is a uniform permutation $\sigma$. With $S_r=\{v:U_v<U_r\}$ and $R_r=S_r\cap\Ball(r,\ell)$, averaging the preceding identity gives
\begin{align*}
    \E_\sigma D(\mu\Vert\hmu_\sigma^{(\ell)})
    &=\E_U\sum_{r=1}^N I_\mu(X_r;X_{S_r\setminus\Ball(r,\ell)}\mid X_{R_r})\\
    &\leq\E_U\sum_{r=1}^N I_\mu(X_r;X_{\Ball(r,\ell)^c}\mid X_{R_r}).
\end{align*}
Conditional on $U_r=t$, the other coordinates belong to $S_r$ independently with probability $t$, while $r$ itself is unpinned. In \eqref{eq:graph_correlation}, the root is unpinned with probability $1-t$, and its mutual information is zero when it is pinned. Thus, for $t<1$,
\[
    \frac1N\sum_{r=1}^N\E_U\left[
        I_\mu(X_r;X_{\Ball(r,\ell)^c}\mid X_{R_r})\middle|U_r=t\right]
    =\frac{\rI_N(\ell+1,t;\mu)}{1-t}.
\]
Integrating over $t$ therefore gives
\begin{equation}\label{eq:KL_correlation_bound}
    \frac1N\E_\sigma D(\mu\Vert\hmu_\sigma^{(\ell)})
    \leq\int_0^1\frac{\rI_N(\ell+1,t;\mu)}{1-t}\,\de t.
\end{equation}
The integrand is bounded by $\log q$; its value at $t=1$ is immaterial.
We may replace $J_t(\ell)$ by $\sup_N\rI_N(\ell,t;\mu_N)$:
this is measurable in $t$, since each finite-$N$ correlation is a polynomial in $t$,
and still satisfies $\limsup_{\ell\to\infty}J_t(\ell)\leq\eps_0$ for every fixed $t$.
Hence
\[
    \sup_N\frac1N\E_\sigma D(\mu\Vert\hmu_\sigma^{(\ell)})
    \leq\int_0^1\left(\frac{J_t(\ell+1)}{1-t}\wedge\log q\right)\,\de t.
\]
Applying Fatou's lemma to $\log q$ minus the integrand gives
\[
    \limsup_{\ell\to\infty}\sup_N\frac1N\E_\sigma D(\mu\Vert\hmu_\sigma^{(\ell)})
    \leq\int_0^1\left(\frac{\eps_0}{1-t}\wedge\log q\right)\,\de t
    =\omega_q(\eps_0).
\]
This proves the claimed bound for every $\eps>\omega_q(\eps_0)$ and all 
$\ell\geq\ell_0(\eps)$. It is easy to see that 
$\omega_q(\eps_0)=\eps_0[\log(e\log(q)/\eps_0)\wedge 1]$.

\subsection{Proof outline for \texorpdfstring{\cref{thm:success}}{Theorem 1}}

The proof of Theorem \ref{thm:success} closely follows the proof 
\cite[Theorem 1.4]{gerschenfeld2007reconstruction}, although some details of the 
statement are different.
The argument relies in a crucial way on the 
structure of the Gibbs measure $\mu$ of Eq.~\eqref{eq:FirstMuG}, 
and on the fact that the distribution of the random graph $G$ is invariant under
relabeling of the vertices. 

The key property of $\mu$ is that the second moment condition implies `overlap concentration.'
Namely if $x^1,x^2\in[q]^N$ are two configurations drawn independently from $\mu_G$,
then their joint empirical distribution (the empirical distribution of pairs of entries 
$(x^1_i,x^2_i)$ for $i=1,\ldots,N$) concentrates around the uniform distribution on $[q]^2$.
This in turn implies that the joint distribution of most subsets of $m$ 
coordinates $x_{i(1)},\ldots,x_{i(m)}$ is also close to uniform (a deduction that uses
exchangeability of $G$ in a crucial way).

Recall that a random graph $G\sim \cG(N,\gamma/N)$ converges locally to a
Galton-Watson tree $T$ with Poisson branching rate $\gamma$. Namely, for any fixed $\ell$
the neighborhood of radius $\ell$ about a uniformly random vertex $i$ in $G$ 
(denoted by $\Ball_i(\ell)$)
converges in distribution to $T_\ell$.
Let $G^{\ge \ell}$ be the graph induced by $\Ball(i,\ell-1)^c$ in $G$.
By a deterministic bound, if the distribution induced by $\mu_{G^{\ge \ell}}$ 
on the boundary of the ball is approximately uniform, then the 
marginal distribution of $\mu_G$ on $\Ball_i(\ell)$ is close to
the Gibbs measure using only edges meeting $\Ball(i,\ell-1)$.
When the radius-$\ell$ ball is a tree, this is precisely $\mu_{G[\Ball_i(\ell)]}$.
At this point we can apply local weak convergence to approximate the latter 
by $\mu_{T_{\ell}}$ to obtain the desired result.

\subsection{Proof outline for \texorpdfstring{\cref{thm:failure}}{Theorem 2}}
\label{sec:OutlineProofFailure}

The proof of Theorem \ref{thm:failure} is the most important technical novelty
of the paper. It naturally splits in two parts. First, the
asymptotics of the relative entropy $D(\mu\Vert \hmu^{(\ell)})$ is expressed in
terms of certain asymptotic objects (belief distributions). Second, a property of these
belief distributions (stated as Theorem \ref{t:reconstruction-implies-free-suboptimal} below) 
is proven that allows us to conclude the proof. The latter property was conjectured by the authors 
and proven using GPT-6.1 (proofs were reviewed and edited by the authors). 

The first part begins noting that, by the chain rule \eqref{eq:KL_chain_rule}, we have
\begin{align}\label{eq:KL_chain_ruleExp}
  \E_G\bracket{\1{Z_G>0}D(\mu\Vert \hmu^{(\ell)})}
  =\sum_{i=1}^N(\oh_i-\uh_i)\, ,
\end{align}
where
\begin{equation}\begin{aligned}\label{eq:entropy_profiles}
  \oh_i &= \E_G\bracket{\1{Z_G>0}\,H_\mu(X_i\mid X_{[i-1]\cap \Ball(i,\ell)})},\\
  \uh_i &= \E_G\bracket{\1{Z_G>0}\,H_\mu(X_i\mid X_{[i-1]})}.
\end{aligned}\end{equation}
By the local convergence property established in the proof of 
Theorem~\ref{thm:success}, the first quantity can be approximated by a 
conditional entropy for the Gibbs measure on the Poisson Galton-Watson tree $T_{\ell}$:
\begin{align}
\lim_{N\to\infty}\frac{1}{N}\sum_{i=1}^N \oh_i  =
  \int_{0}^1
\E\big[H_{\mu_{T_{\ell}}}(X_{\treeroot}\mid X_{S^\circ(t)\cap V(T_{\ell})}) \big]\, \de t\, ,
\end{align}
where $S^\circ(t):=S(t)\setminus\{\treeroot\}$, so that the root is unpinned and
each other vertex is pinned independently with probability $t$.
Intuitively, $t$ corresponds to the rescaled time $i/N$.
The posterior of $X_{\treeroot}$ is an element of the $(q-1)$-dimensional
simplex $\sP([q])$. Its law
$\pi_{\ell,t}$ converges to, as $\ell\to\infty$, the law of the root marginal
under the free boundary measure, which we denote by $\pi^0_\free(t)$.

We hence have
\begin{align}
  \lim_{\ell\to\infty}\lim_{N\to\infty}\frac{1}{N}\sum_{i=1}^N \oh_i  =
    \int_{0}^1\int_{\sP([q])}\! \ent(\nu)
     \pi^0_{\free}(t)(\de\nu)\, \de t\, .
\end{align}
Remarkably, we can use a result of \cite{coja2018information} to show that 
the average of the terms $\uh_i$ can also be expressed in the same form,
provided  $\pi^0_{\free}(t)$ is replaced by $\pi^0_{\bayes}(t)$, the `Bayes belief distribution',
whence
\begin{equation}\label{eq:KL_free_Bayes}
\begin{aligned}
  &\lim_{\ell\to\infty}\lim_{N\to\infty}\frac{1}{N} \E_G\bracket{\1{Z_G>0}D(\mu\Vert \hmu^{(\ell)})} \\
  &\qquad=\int_{0}^1\Big\{\int_{\sP([q])}\! \ent(\nu) \pi^0_{\free}(t)(\de\nu)
     -\int_{\sP([q])} \! \ent(\nu)\pi^0_{\bayes}(t)(\de\nu)\Big\}\, \de t\, .
\end{aligned}
\end{equation}
The Bayes distribution $\pi_{\bayes}(t)$ is chosen as a maximizer
of the Bethe free energy $\sB_t$. The claim follows by showing that
$\pi^0_{\bayes}(t) \neq \pi^0_{\free}(t)$ for some $t$ in a set of positive measure.

At this point we can make connection with the main assumption of Theorem \ref{thm:failure},
which is that $\lim_{\ell\to\infty}\rI_{\infty}(\ell,t)\ge I_0>0$ for all
$t$ in a non-empty open interval. It turns out that
\begin{align}\label{eq:KL_free_known}
\lim_{\ell\to\infty}\rI_{\infty}(\ell,t) = 
\int_{\sP([q])}\! \ent(\nu)\, \pi_{\free}(t)(\de\nu)
     -\int_{\sP([q])} \! \ent(\nu) \,\pi_{\known}(t)(\de\nu)\, ,
\end{align}
where $\pi_{\known}(t)$ is the limiting root belief law obtained by revealing
the level-$\ell$ boundary in 
addition\footnote{There is a slight difference between
the distributions $\pi^0_{\free/\known}(t)$ and 
$\pi_{\free/\known}(t)$ in that, for either fixed point
$\pi\in\{\pi_\free(t),\pi_\known(t)\}$,
$\int\ent\,\de\pi=(1-t)\int\ent\,\de\pi^0$.} to the pins in $V_{\ell-1}$.

The proof is completed by showing that, if the difference on the right-hand 
side of Eq.~\eqref{eq:KL_free_known} does not vanish (for $t$ in a non-empty open interval),
then the integrand in the right-hand side of Eq.~\eqref{eq:KL_free_Bayes} is also strictly positive
for a potentially different interval of $t$.  
This fact is formalized in the theorem below.
\begin{theorem}\label{t:reconstruction-implies-free-suboptimal}
    Assume that $\psi(x,y)>0$ for all $x,y\in[q]$ and that $\langle v,\psi v\rangle < 0$ strictly for all nonzero $v\in\R^q$ with $\langle v,\vone\rangle=0$.
    If there exists a right-continuity point $t$ of $\pi_\free$ such that
    $\pi_\free(t) \neq \pi_\known(t)$, then there exists an interval $(r - \eta, r]$
    of measure $\eta > 0$, such that for all $s\in (r - \eta, r]$, $\pi_\free(s)$ is 
    not a global maximizer of $\sB_s$.
\end{theorem}

\section{Definitions, assumptions, and basic facts}
\label{sec:Prelim}

In this section we state the precise second moment condition for Theorem \ref{thm:success}
and Theorem \ref{thm:failure} (Section \ref{sec:SecondMomentCondition}),
and will then state some general facts about  local convergence of the graph 
$G\in\cG(N,\gamma/N)$ to the Galton-Watson tree $T$ (Section \ref{sec:local_coupling}),
belief propagation (Section \ref{sec:belief_propagation}),
and Gibbs measures (Section \ref{sec:elementary_facts}).

\subsection{Second moment condition}
\label{sec:SecondMomentCondition}

For $N\in\N$ and $x,x^1,x^2\in[q]^N$, define the empirical distributions
\[ \pi(x)=\frac1N\sum_{i=1}^N\delta(x_i)\in\sP([q]) \qquad\text{and}\qquad \pi_2(x^1,x^2)=\frac1N\sum_{i=1}^N\delta((x^1_i,x^2_i))\in\sP([q]^2), \]
where $\sP(\Omega)$ denotes the set of probability measures on a finite set $\Omega$, and let $\rho=\Unif([q])$; the uniform law on $[q]^2$ is $\rho_{0,2}$.
For a graph $H=(V(H),E(H))$ on $N$ vertices, let
\[ w_H(x) = Z_H \mu_H(x) = \prod_{\set{u,v}\in E(H)}\psi(x_u,x_v) \]
be the unnormalized Gibbs measure of $x\in[q]^N$.
For $\eps,\eps'>0$, define
\[ Z_{\mathrm{bal},\eps} = \sum_{x:\norm{\pi(x)-\rho}_\TV<\eps}w_H(x) \qquad\text{and}\qquad
Y_{\eps,\eps'} = \sum_{\substack{(x^1,x^2): \norm{\pi(x^j)-\rho}_\TV<\eps\text{ for }j=1,2\\ \norm{\pi_2(x^1,x^2)-\rho_{0,2}}_\TV\geq\eps'}}w_H(x^1)w_H(x^2), \]
so that $Z_H-Z_{\mathrm{bal},\eps}$ is the contribution to $Z_H$ of configurations with unbalanced color profile, and $Y_{\eps,\eps'}$ is the contribution to $Z_H^2$ of balanced pairs whose overlap profile is $\eps'$-far from uniform.
\begin{condenv}\label{condition:second_moment}
    The model $\psi$ satisfies the \emph{second moment condition at density $\gamma$} 
    if, letting $Z=Z_H$ for $H\sim\mc G(N,\gamma_N/N)$ an Erd\H os--R\'enyi graph on $N$ 
    vertices with edge probability $\gamma_N/N$, the following holds for every sequence $\gamma_N$ with 
    $|\gamma_N-\gamma|=o(N^{-1/2})$. For some fixed $\delta\in(0,1)$, define the high probability
    event $\Omega_\delta:=\{H: \; ||E(H)|-\gamma_N N/2| \leq N^{(1+\delta)/2}\}$:
    \begin{enumerate}[label=(\roman*), ref=(\roman*)]
        \item\label{item:condition_balance} For every $\eps>0$, there exists $c>0$ such that 
        $\E[Z-Z_{\mathrm{bal},\eps};\Omega_\delta]\leq e^{-cN}\,\E[Z;\Omega_\delta]$ for all sufficiently large~$N$;
        \item\label{item:condition_overlap} For every $\eps'>0$, there exist $\eps,c>0$ such that $\E[Y_{\eps,\eps'};\Omega_\delta]\leq e^{-cN}\,\E[Z;\Omega_\delta]^2$ for all sufficiently large~$N$;
        \item\label{item:condition_lower_tail} For every $\eta>0$, $\P\paren{Z\leq e^{-\eta N}\E[Z;\Omega_\delta]}=o_N(1)$.
    \end{enumerate}
    (Here and below $\E[X;\Omega_\delta]=\E[X\mathbbm{1}_{\Omega_\delta}]
    $ denotes the expectation of $X$ over $H\in\Omega_\delta$.)
\end{condenv} 

\begin{remark}
 The specific form of the above assumption is dictated by the desire to make it easy to check 
 on concrete graph models, while avoiding un-necessary technical complications in the proof of 
  Theorem \ref{thm:success}. 
 In particular, the truncation on the number of edges $\Omega_{\delta}$ 
 is necessary --in some cases-- for the second moment condition to hold. 
 
 The requirement that \ref{item:condition_balance} to  \ref{item:condition_lower_tail} 
 hold for all $\gamma_N$ with $|\gamma_N-\gamma|=o(N^{-1/2})$ can be avoided (it is sufficient
 to require $\gamma_N=\gamma$) but in practice it is a byproduct of checking the condition at $\gamma$.
\end{remark}

\subsection{Local convergence of \texorpdfstring{$G\sim\cG(N,\gamma/N)$}{sparse random graphs}}\label{sec:local_coupling}

We denote by $T$ the infinite depth 
Galton--Watson tree with Poisson branching rate $\gamma$,
rooted at $\treeroot$, and for any $\ell\ge 0$, we let
$T_{\ell}$ denote its truncation to vertices at distance at most $\ell$ from the root.
In particular, $T_0=\{\treeroot\}$.

The relevance of $T$ to the study of $G\sim\cG(N,\gamma/N)$ follows from the following
standard result (\cite[Proposition 2.6]{dembo2010gibbs} proves the unmarked version, but the 
marked case is an immediate modification).
\begin{lemma}\label{lemma:local_coupling}
    For $\ell\geq1$, let $\cG_*(\ell, S)$ be the 
    space of finite rooted graphs of depth (maximum distance from the root) at most $\ell$ 
    with marks on the vertices taking value in the Borel space $S$.
    Let $f:\cG_*(\ell, S)\to\R$ be a bounded measurable function and, for $G=(V,E)$, 
    a finite graph with i.i.d. vertex marks from $S$, let $G[\Ball(r,\ell)]$ be
    the subgraph of $G$ induced by the vertices at distance at most $\ell$ from 
    a uniformly random vertex $r\in V$.

    For $G\sim\cG(N,\gamma/N)$, and $T_\ell$  a Galton-Watson tree Pois$(\gamma)$ 
    branching, and i.i.d. vertex marks from $S$, we have, almost surely,
    \begin{align}
        \lim_{N\to\infty}\frac1N\sum_{r=1}^N f(G[\Ball(r,\ell)])=\E[f(T_\ell)].
    \end{align}
\end{lemma}
In the following, we later use uniform priorities $U_v\sim\Unif([0,1])$ as marks.

We also state a standard tail bound on neighborhood sizes 
in $G\sim \cG(N,\gamma/N)$ (this is a minor modification of \cite[Proposition 5.12]{dembo2010gibbs}.)
\begin{lemma}\label{lemma:ball_moments}
    Let $G\sim\mc G\paren{N,\frac{\gamma}{N}}$, $r\in[N]$, and $\ell\geq1$ fixed.
    For every $z\geq1$ there exists $M=M(z,\gamma,\ell)<\infty$, independent of $N$, such that
    \[ \E\bracket{z^{\abs{\Ball(r,\ell)}}} \leq M. \]
    Consequently, $\P\paren{\abs{\Ball(r,\ell)}\geq b}\leq Mz^{-b}$ for all $b>0$.
    The same bounds (with the same proof) hold for the number of vertices in the first $\ell$ generations of a $\Pois(\gamma)$ Galton--Watson tree.
\end{lemma}

\subsection{Belief propagation}
\label{sec:belief_propagation}

It is a standard fact \cite{mezard_montanari} that
conditional marginals of $\mu_{T_{\ell}}$ satisfy a recursion, 
also known as belief propagation (BP).
Namely, for any $i\in V_{\ell}$, let $T_{\ell,i}$ be the subtree of $T_{\ell}$
induced by $i$ and its descendants, and $S_i(t):=S(t)\cap V(T_{\ell,i})$.
Write $D(i)$ for the children of $i$.
Let $\nu_{t,i}\in \cuP([q])$ denote the
conditional marginal of $x_i$ under the measure $\mu_{T_{\ell,i}}$, given $x_{S_i(t)}=x^*_{S_i(t)}$. 

Then we have the recursion
\begin{align}
\overline{\nu}_{t,i}(x) &:= \frac{1}{Z_{t,i}}\prod_{j\in D(i)} \sum_{y\in [q]}\psi(x,y)\nu_{t,j}(y)\, ,\label{eq:BP1}\\
\nu_{t,i}& = \begin{cases}
    \delta_{x_i^*}& \mbox{if $i\in S(t)$,}\\
    \overline{\nu}_{t,i} & \mbox{otherwise.} 
    \end{cases}\label{eq:BP2}
\end{align}

\begin{remark}\label{rmk:BP_approximation}
 Since the neighborhood of most vertices in $G\sim\cG(N,\gamma/N)$ is a tree with high probability,
 by Lemma \ref{lemma:local_coupling}, the above recursion yields an algorithm that
 successfully computes the finite-window marginals comprising $\hmu^{(\ell)}$ at most vertices and indeed
 can be shown enjoys the guarantees of Theorem \ref{thm:success}. The algorithm can be also 
 implemented in parallel with total complexity $O(\ell q^2|E(G)|)$ \cite{mezard_montanari}.
\end{remark}

\subsection{Elementary facts about Gibbs measures}
\label{sec:elementary_facts}

We recall some elementary facts about local Gibbs measures used below.
\begin{fact}\label{fact:restriction}
    If $H'$ is a subgraph of $H$ and $w_H(x)>0$, then $w_{H'}(x_{V(H')})>0$. Consequently, any conditioning event with positive probability under $\mu_H$ also has positive probability under $\mu_{H'}$, when it involves only vertices of $H'$.
\end{fact}

\begin{fact}[Markov property]\label{fact:markov}
    If $V(H)=A\sqcup B\sqcup C$ is a partition of the vertices of $H$,
    and no edge joins $A$ to $C$, then $X_A$ and $X_C$ are conditionally independent given $X_B$. Their conditional law on $A$ is determined by the factors on edges meeting $A$ and the fixed spins on $B$.
\end{fact}

\begin{fact}\label{fact:leaf_marginalization}
    Deleting a leaf of a tree and summing over its spin multiplies every remaining configuration weight by $q\opsi$. Thus deleting leaves preserves the marginal on the remaining vertices, and every forest has a positive partition function.
\end{fact}

%
%**************************************************************
%
\section{Proof of \texorpdfstring{\cref{thm:success}}{Theorem 1}}
\label{sec:proof_success}

\subsection{Comparing the graph to the Galton--Watson tree}

We begin by establishing that, if the Gibbs measure 
of the graph obtained by removing the radius-$(\ell-1)$ ball around a vertex 
$r$ has near-uniform marginal law on the inner boundary,
then the law of spins in the ball is nearly the same under $\mu_G$
and under the Gibbs measure using only  edges meeting the interior of the ball.
This is a standard fact, see e.g. 
\cite[Lemma 3.3]{gerschenfeld2007reconstruction}, but we provide a proof for completeness in
Appendix \ref{sec:ProofLemma1} 
\begin{lemma}\label{lemma:1}
    Fix a positive integer $\ell$, a vertex $r\in V$, and a graph $G$ with $Z_G>0$.
    Let 
    \[ \dBall_r = \partial \Ball(r,\ell) = \set{v\in V:\dist(r,v)=\ell}, \]
    let $G^\leq$ be the subgraph of $G$ with vertex set $\Ball(r,\ell)$ and edge set $\set{e\in E:e\cap \Ball(r,\ell-1)\neq\emptyset}$, and let
    \[ G^> = G\bracket{\set{v\in V:\dist(r,v)\geq\ell}} \]
    be the induced subgraph on the complement of $\Ball(r,\ell-1)$.
   Then
    \[ \norm{\mu_{G^\leq}(x_{\Ball(r,\ell)}\in\, \cdot\,)-\mu_G(x_{\Ball(r,\ell)}\in\, \cdot\,)}_\TV \leq 4q^{\abs{\dBall_r}}\norm{\mu_{G^>}(x_{\dBall_r}\in\, \cdot\,)-\rho_{0,\dBall_r}}_\TV. \]
\end{lemma}

Recall $G\sim\mc G\paren{N,\gamma/N}$, and using the notation of \cref{lemma:1}, 
let $G^>=(V^>,E^>)$.
For any fixed $\ell$, and $r$ independent of $G$, note that for each subset 
$U\subseteq V$, the event $\set{V^>=U}$ is measurable with respect to the edges with 
at least one endpoint in $V\setminus U$, and hence is independent of the set 
of edges with both endpoints in $U$; the same is true of the event $\set{V^>=U,\dBall_r=D_0}$ for any
 $D_0\subseteq U$, since $\dBall_r$ is the set of vertices of $U$ adjacent to $\Ball(r,\ell-1)=V\setminus U$.
Thus, the distribution of $\abs{V^>}$ is simply the distribution of $N-\abs{\Ball(r,\ell-1)}$, 
and conditioned on $\set{V^>=U,\dBall_r=D_0}$ with $\abs{U}=N'$, the graph $G^{>}$ is distributed as 
$\mc G\paren{N',\gamma/N}$ with $D_0$ a fixed (deterministic) subset of its vertices.

\cref{condition:second_moment} implies the following local uniformity statement for the measure
 outside a ball.
 \begin{proposition}\label{proposition:local_uniformity}
    Assume \cref{condition:second_moment} at density $\gamma$.
    Then for every fixed $\ell\geq1$ and $r\in V$, for $G\sim\mc G\paren{N,\gamma /N}$, in the notation of \cref{lemma:1},
    \[ \E\norm{\mu_{G^>}(x_{\dBall_r}\in\, \cdot\,)-\rho_{0,\dBall_r}}_\TV = o_N(1), \]
    with the convention that the total variation distance is $1$ when $Z_{G^>}=0$
     (which by Fact \ref{fact:restriction} implies $Z_G=0$).
\end{proposition}

Before proving \cref{proposition:local_uniformity}, we prove two important facts.
The first one establishes that, under Condition \ref{condition:second_moment} 
 a certain `overlap concentration property' holds for the Gibbs measure on a random graph 
 with average degree close to $\gamma$.
 Here, overlap concentration refers to the fact that the joint empirical distribution of
 two configurations $(x^1,x^2)\sim \mu^{\otimes 2}_H$ is close to the uniform
  measure $\rho_{0,2}$ with high probability.
This result is already proven in the literature,
 see e.g. \cite[Section 4.2]{gerschenfeld2007reconstruction}.
\begin{lemma}\label{lemma:overlap_concentration}
    Assume \cref{condition:second_moment} at density $\gamma$, and fix $\eps'>0$.
    For every sequence $\gamma_N$ with $|\gamma_N-\gamma|=o(N^{-1/2})$, there exists $c>0$ such that,
     with probability at least $1-o_N(1)$ over $H\sim\mc G(N,\gamma_N/N)$, we have $Z_H>0$ and
    \[ \mu_H^{\otimes2}\paren{\norm{\pi_2(x^1,x^2)-\rho_{0,2}}_\TV>\eps'} \leq e^{-cN}, \]
    where $\mu_H^{\otimes2}$ is the law of two independent samples $x^1,x^2$ from $\mu_H$.
\end{lemma}
\begin{proof} 
    Let $\eps,c_2$ be as in \cref{condition:second_moment}\ref{item:condition_overlap} for $\eps'$, let $c_1$ be as in \cref{condition:second_moment}\ref{item:condition_balance} for this $\eps$,
     and set $\eta=\frac18\min(c_1,c_2)$. 
    For sufficiently large $N$, consider the events
    \[ \Omega_1 = \set{Z-Z_{\mathrm{bal},\eps}\leq e^{-c_1N/2}\E[Z;\Omega_\delta]}, \qquad
    \Omega_2 = \set{Y_{\eps,\eps'}\leq e^{-c_2N/2}\E[Z;\Omega_\delta]^2}, \]
    \[ \text{and}\qquad
    \Omega_3 = \set{Z>e^{-\eta N}\E[Z;\Omega_\delta]}.\]
    Note that \cref{condition:second_moment}\ref{item:condition_lower_tail} 
    implies $\E[Z;\Omega_\delta]>0$ for large $N$. 
    
    By \cref{condition:second_moment} and Markov's inequality, $\P(\Omega_\delta\cap\Omega_1^c)\leq e^{-c_1N/2}$ and $\P(\Omega_\delta\cap\Omega_2^c)\leq e^{-c_2N/2}$, while $\P(\Omega_3^c)=o_N(1)$. Also $\P(\Omega_\delta^c)=o_N(1)$ by binomial concentration. On $\Omega_3$, $Z>0$ and $\mu_H$ is defined.
    A pair $(x^1,x^2)$ with $\norm{\pi_2(x^1,x^2)-\rho_{0,2}}_\TV\geq\eps'$ either has 
    $\norm{\pi(x^j)-\rho_{0,1}}_\TV\geq\eps$ for some $j\in\set{1,2}$, or is counted in $Y_{\eps,\eps'}$; hence
    \[ \mu_H^{\otimes2}\paren{\norm{\pi_2-\rho_{0,2}}_\TV\geq\eps'} \leq \frac{2Z\paren{Z-Z_{\mathrm{bal},\eps}}+Y_{\eps,\eps'}}{Z^2}. \]
    On $\Omega_1\cap\Omega_2\cap\Omega_3$,
    \[ \frac{2\paren{Z-Z_{\mathrm{bal},\eps}}}{Z} \leq 2e^{-(c_1/2-\eta)N} \qquad\text{and}\qquad \frac{Y_{\eps,\eps'}}{Z^2} \leq e^{-(c_2/2-2\eta)N}, \]
    and $\frac{c_1}2-\eta$ and $\frac{c_2}2-2\eta$ are both at least
     $\frac14\min(c_1,c_2)$, so the claim holds for large $N$ with $c=\frac18\min(c_1,c_2)$, since 
     $\P(\Omega_\delta^c)+e^{-c_1N/2}+e^{-c_2N/2}+\P(\Omega_3^c)=o_N(1)$.
\end{proof}

The next lemma establishes that overlap concentration implies that,
for an arbitrary measure on the product space $[q]^N$, if the overlap concentrates, then 
the joint distribution of most subsets of $j=O(1)$ variables is approximately uniform.
See \cite[Proposition 3.2]{gerschenfeld2007reconstruction} which established such a result in the context of Gibbs measures on
random graphs, and \cite[Proposition 2.2]{sznitman2006topics} for the special case of symmetric probability 
measures.
\begin{lemma}\label{lemma:overlap_to_uniformity}
    Let $\mu$ be an arbitrary probability measure on $[q]^N$, and let $\eps',\kappa\geq0$ satisfy
    \[ \mu^{\otimes2}\paren{\norm{\pi_2(x^1,x^2)-\rho_{0,2}}_\TV\geq\eps'} \leq \kappa. \]
    Then, for a uniformly random $j$-element subset $U\subseteq[N]$, with $1\leq j\leq N$,
    \[
        \E_U\norm{\mu(x_U\in\, \cdot\,)-\rho_{0,U}}_\TV
        \leq\frac12\sqrt{(1+q\eps')^j-1+q^j\kappa}.
    \]
\end{lemma}
\begin{proof}
  Let $K=\abs{\{i:x_i^1=x_i^2\}}$ for $x^1,x^2\sim\mu$ independently, and write $\mu_U$ for the marginal on $U$. Then
    \[
        \E_U\sum_{a\in[q]^U}\mu_U(a)^2
        =\E\frac{\binom Kj}{\binom Nj}
        \leq\E\left(\frac KN\right)^j
        \leq(1/q+\eps')^j+\kappa.
    \]
    The last inequality uses $K/N=\sum_a\pi_2(x^1,x^2)(a,a)\leq1/q+\eps'$,
    where the inequality holds with probability at least $1-\kappa$ by the assumption of the lemma.
    By Cauchy--Schwarz and then Jensen's inequality,
    \[
        \E_U\norm{\mu_U-\rho_{0,U}}_\TV
        \leq\frac12\sqrt{q^j}\E_U\sqrt{\sum_{a\in[q]^U}\paren{\mu_U(a)-\frac{1}{q^j}}^2} 
        \leq\frac12\sqrt{q^j\E_U\sum_{a\in[q]^U}\mu_U(a)^2-1},
    \]
    which proves the claim.
\end{proof}

We are now in position to prove \cref{proposition:local_uniformity}.
\begin{proof}[Proof of \cref{proposition:local_uniformity}]
  Fix $\zeta>0$ a small number.
    By \cref{lemma:ball_moments} (with radius $\ell$, $z=e$), choose $J=J(\zeta)$ with
    \[ \P\paren{\abs{\dBall_r}>J}\leq\P\paren{\abs{\Ball(r,\ell)}>J}\leq Me^{-J}\leq\zeta, \] 
    and let $\Omega=\set{\abs{\Ball(r,\ell)}\leq\log N}$, so $\P(\Omega^c)\leq M/N$.
    Condition on $\set{V^>=U,\dBall_r=D_0}$ with $N':=\abs U\geq N-\log N$ and $j:=\abs{D_0}\leq J$.
    As noted  after \cref{lemma:1},  conditionally on $\set{V^>=U,\dBall_r=D_0}$ we have $G^>\sim\mc G\paren{N',\gamma /N}$ with
     $D_0$ deterministic.
    Let $\gamma_{N'}=\gamma N'/N$. Then $G^>\sim\mc G(N',\gamma_{N'}/N')$ and
    $|\gamma_{N'}-\gamma|\leq\gamma\log N/N=o((N')^{-1/2})$.
    Since this graph law is invariant under permutations of its vertex set while $D_0$ is deterministic,
    \[ \E\bracket{\norm{\mu_{G^>}(x_{\dBall_r}\in\, \cdot\,)-\rho_{0,\dBall_r}}_\TV\middle|V^>=U,\,\dBall_r=D_0} = \E_{H\sim\mc G(N',\gamma_{N'}/N')}\E_{U'}\norm{\mu_H(x_{U'}\in\, \cdot\,)-\rho_{0,U'}}_\TV, \]
    where $U'$ is an independent uniformly random $j$-element subset of the vertices of $H$.
    We use the convention that the total variation distance is $1$ when $Z_H=0$.
    
    Fix $\eps'=\eps'(\zeta,J)>0$ with $\frac12\sqrt{(1+q\eps')^J-1}\leq\zeta$. 
    For $H\sim\mc G(N',\gamma_{N'}/N')$, define the event
    \[
        \mathcal A_{N'}(c):=\left\{H:\ Z_H>0,\quad
        \mu_H^{\otimes2}\paren{\norm{\pi_2-\rho_{0,2}}_\TV>\eps'/2}\leq e^{-cN'}\right\}.
    \]
    Applying \cref{lemma:overlap_concentration} implies that there are $c>0$ and
    $\eps_N=o_N(1)$ such that
    \[
        \P\paren{\mathcal A_{N'}(c)}\geq 1-\eps_N
        \qquad \forall N': \, N-\log N\leq N'\leq N.
    \]
     Indeed, if no such $c$ existed, for each $k$ one could choose arbitrarily large $N$ and a 
     corresponding $N'$ such that $\P\paren{\mathcal A_{N'}(1/k)}<1-1/k$.
      Choosing these $N'$ strictly increasing and extending $\gamma_{N'}=\gamma N'/N$ by $\gamma_N=\gamma$ 
      elsewhere produces a sequence with $|\gamma_N-\gamma|=o(N^{-1/2})$, contradicting the lemma.

On $\mathcal A_{N'}(c)$, applying \cref{lemma:overlap_to_uniformity} with $N$ sufficiently large so that $1\leq j \leq J\leq N'$ (where the case $j=0$ trivially yields 0 total variation distance as $Z_H>0$) yields that for a uniformly random $j$-element subset $U'\subseteq[N']$,
    \begin{align*}
    \E_{U'}\norm{\mu_H(x_{U'}\in\, \cdot\,)-\rho_{0,U'}}_\TV & \leq 
    \frac12\sqrt{(1+q\eps')^J-1+q^Je^{-cN'}} \\
    & \le \frac12\sqrt{(1+q\eps')^J-1+q^Je^{-cN/2}} =:\Delta_N\, .
    \end{align*}
    Combining the conditional upper bound in the last line
    with the  bounds above on the probability of the bad events, 
    we get
    \begin{align*}
     \E\norm{\mu_{G^>}(x_{\dBall_r}\in\, \cdot\,)-\rho_{0,\dBall_r}}_\TV
     &\le \P\paren{\abs{\dBall_r}>J}+\P(\Omega^c)
       +\P\paren{G^>\notin\mathcal A_{\abs{V^>}}(c),\,\Omega,\,\abs{\dBall_r}\leq J}\\
     &\quad+\Delta_N\\
     &\le \zeta + \frac MN + \eps_N + \Delta_N\, .
     \end{align*} 
    Therefore
    \[ \limsup_{N\to\infty}\E\norm{\mu_{G^>}(x_{\dBall_r}\in\, \cdot\,)-\rho_{0,\dBall_r}}_\TV
       \leq \zeta+\frac12\sqrt{(1+q\eps')^J-1}\leq 2\zeta.  \]
    Since $\zeta>0$ is arbitrary, the proposition follows.
\end{proof}

We finally combine \cref{lemma:1} and \cref{proposition:local_uniformity} to yield the final and main result of this subsection.
\begin{proposition}\label{proposition:1_2_combined}
    Assume \cref{condition:second_moment} at density $\gamma$, and fix $\ell\geq1$ and $r\in V$.
    Then for $G\sim\mc G\paren{N,\gamma/N}$, in the notation of \cref{lemma:1},
    \[ \E\bracket{\1{Z_G>0}\norm{\mu_{G^\leq}(x_{\Ball(r,\ell)}\in\, \cdot\,)-\mu_G(x_{\Ball(r,\ell)}\in\, \cdot\,)}_\TV} = o_N(1), \]
    at a rate depending only on $q,\gamma,\psi,\ell$.
\end{proposition}
\begin{proof}
    By \cref{lemma:1} and \cref{proposition:local_uniformity}, we can choose 
    $\delta_N\ge 1/N$ with  $\lim_{N\to \infty}\delta_N=0$ such that the following events hold with 
    probability converging to one as $N\to \infty$ (with $\dBall_r=\dBall(r,\ell)$):
    \begin{align}
    \cE_1&:=\Big\{G: \, |\dBall_r|\le \log_q \frac{1}{\sqrt{\delta_N}} \Big\}\, ,\\
    \cE_2&:=\Big\{G: \, 
    \norm{\mu_{G^>}(x_{\dBall_r}\in\, \cdot\,)-\rho_{0,\dBall_r}}_\TV\le \delta_N \Big\}\, ,
    \end{align}
  (Note indeed that, by Lemma \ref{lemma:ball_moments}, for any $c_0>0$,
   $\abs{\dBall_r}\le c_0\log N$ with high probability.)
  By Lemma \ref{lemma:1}, on the event $\cE_1\cap \cE_2$,
    \begin{align*}
        \norm{\mu_{G^\leq}(x_{\Ball(r,\ell)}\in\, \cdot\,)-\mu_G(x_{\Ball(r,\ell)}\in\, \cdot\,)}_\TV
        &\leq 4q^{\abs{\dBall_r}}\norm{\mu_{G^>}(x_{\dBall_r}\in\, \cdot\,)-\rho_{0,\dBall_r}}_\TV \\
        &\leq 4\sqrt{\delta_N}.
    \end{align*}
   Hence
    \[ \E\bracket{\1{Z_G>0}\norm{\mu_{G^\leq}(x_{\Ball(r,\ell)}\in\, \cdot\,)-
    \mu_G(x_{\Ball(r,\ell)}\in\, \cdot\,)}_\TV} \leq 
    \P\big(\cE_1^c\cup \cE_2^c\big)+4\sqrt{\delta_N} = o_N(1). \qedhere \]
\end{proof}

\subsection{Completing the proof of Theorem \ref{thm:success}}
We will use the following elementary bound. 
Let $\{X_i,Y_i:i\in\{1,2\}\}$ be random variables with $X_i\in[q]$.
Then,  
\begin{align}\label{eq:conditional_entropy_continuity}
    &\abs{H(X_1\mid Y_1)-H(X_2\mid Y_2)}\leq\tau\log q+h(\tau)\, ,\\
 &\tau:=\norm{P_{X_1Y_1}-P_{X_2Y_2}}_\TV\, ,\nonumber
\end{align}
where  $h(u)=-u\log u-(1-u)\log(1-u)$ is the binary entropy function.
To see this, we can assume without loss of generality that $(X_1,Y_1)$, $(X_2,Y_2)$
are distributed according to the optimal coupling of $P_{X_1Y_1}$ and $P_{X_2Y_2}$, 
and define $U:={\boldsymbol 1}\{(X_1,Y_1)=(X_2,Y_2)\}$, so that $\P(U=0)=\tau$.
Then,
\begin{align*} 
H(X_1\mid Y_1) &= H(X_1\mid Y_1,U)+H(U\mid Y_1)-H(U\mid X_1,Y_1)\\
&\le (1-\tau)H(X_1\mid Y_1,U=1)+\tau H(X_1\mid Y_1,U=0)+h(\tau)\\
&\le (1-\tau)H(X_2\mid Y_2,U=1)+\tau \log q+h(\tau)\\
&\le H(X_2\mid Y_2)+\tau \log q+h(\tau)\, .
\end{align*}
By exchanging indices $1$, $2$, we obtain the bound \eqref{eq:conditional_entropy_continuity}.

    For $G\sim\mc G(N,\gamma/N)$, \cref{condition:second_moment}\ref{item:condition_lower_tail} with $\eta=1$ gives $A_N:=\E[Z_G;\Omega_\delta]>0$ for all large $N$ and
    \[ \P(Z_G=0)\leq\P(Z_G\leq e^{-N}A_N)=o_N(1). \]
    We will set $\rI_N(\ell,t;\mu_G)=0$ when $Z_G=0$.

    Fix $\ell\geq 1$ and $t\in [0,1]$. 
    Applying \cref{proposition:1_2_combined}, we obtain
    \begin{align}
        \eps_N&:=\sup_r\E_G\tau_r
        =o_N(1), \;\;\;\;
        \tau_r:= \norm{(\mu_G)_{\Ball(r,\ell)}-(\mu_{G_r^\leq})_{\Ball(r,\ell)}}_\TV\, ,
    \end{align}
    Applying Eq.~\eqref{eq:conditional_entropy_continuity} 
   gives, for every $R\subseteq\Ball(r,\ell-1)$,
    \begin{align}
        &\abs{I_{\mu_G}(X_r;X_{\dBall_r}\mid X_R)
               -I_{\mu_{G_r^\leq}}(X_r;X_{\dBall_r}\mid X_R)}\nonumber\\ 
        &\quad\leq
        \abs{H_{\mu_G}(X_r\mid X_R)-H_{\mu_{G_r^\leq}}(X_r\mid X_R)}
        +\abs{H_{\mu_G}(X_r\mid X_{R\cup\dBall_r})-H_{\mu_{G_r^\leq}}(X_r\mid X_{R\cup\dBall_r})}
        \label{eq:mutual_information_restriction}\\ 
        &\quad\leq4\tau_r\log q+2h(\tau_r),\nonumber
    \end{align}

    Let $R\subseteq\Ball(r,\ell-1)$ include each vertex of $\Ball(r,\ell-1)$ 
    independently with probability $t$ and define
 \begin{align*}
  \overline F_N:=\frac1N\sum_{r=1}^NF_r, \;\;\;\;\;
        F_r:=\E_R I_{\mu_{G_r^\leq}}\paren{X_r;X_{\partial\Ball(r,\ell)}\mid X_R},
  \end{align*}
Using the bound of Eq.~\eqref{eq:mutual_information_restriction} 
on the event $\set{Z_G>0,\tau_r\leq a}$,
and the fact that
both mutual informations in \eqref{eq:mutual_information_restriction} lie in $[0,\log q]$, 
we obtain
    \begin{align*}
        \E_G\abs{\rI_N(\ell,t;\mu_G)-\overline F_N}
        &\leq4a\log q+4h(a)
          +\left(\P(Z_G=0)+\frac1N\sum_{r=1}^N\P(\tau_r>a)\right)\log q\\
        &\leq4a\log q+4h(a)+\left(\P(Z_G=0)+\frac{\eps_N}{a}\right)\log q,
    \end{align*}
  Letting $N\to\infty$ followed by $a\to 0$, we get
  \[
       \lim_{N\to\infty}  \E_G\abs{\rI_N(\ell,t;\mu_G)-\overline F_N}=0.
    \]
    On the other hand, since $F_r$ depends on $G$ only via 
    $G[\Ball(r,\ell)]$, and is bounded,
     \cref{lemma:local_coupling} and Eq.~\eqref{eq:tree_correlation} imply
    \[
        \plim_{N\to\infty}\overline F_N=\rI_\infty(\ell,t).
    \]
   The last two displays yield the claim $\plim_{N\to\infty}\rI_N(\ell,t;\mu_G)=\rI_\infty(\ell,t)$.

For the `as a consequence' claim, apply \eqref{eq:KL_correlation_bound}
on $\{Z_G>0\}$ and average over $G$. Vertex exchangeability removes the
average over the sampling order. Since $0\leq\rI_N(\ell+1,t)/(1-t)\leq\log q$,
the convergence in probability just proved and dominated convergence imply
\[
  \limsup_{N\to\infty}\frac1N\E_G\bracket{\1{Z_G>0}D(\mu\Vert\hmu^{(\ell)})}
  \leq\int_0^1\frac{\rI_\infty(\ell+1,t)}{1-t}\,\de t.
\]
The integrand is again bounded by $\log q$. The assumed tree correlation decay
and a second application of dominated convergence make the right-hand side tend
to zero as $\ell\to\infty$, proving the claim.

\section{Background for the proof of Theorem \ref{thm:failure}}
\label{sec:PrelimFailure}

As anticipated in the outline of Section \ref{sec:OutlineProofFailure},
the proof of Theorem \ref{thm:failure}  relies on certain properties 
of the law of BP messages on a $\Pois(\gamma)$ Galton-Watson tree. 
This section presents some background facts, which are somewhat 
scattered in the literature.

\subsection{Distributional BP recursions (a.k.a. `state evolution')}

Recall that $\sP([q])$ is the space of probability measures on $[q]$, which we identify with 
the simplex (endowed with the topology of $\bbR^q$):
\begin{equation}\label{e:simplex}
  \sP([q]) = \{ v \in [0,1]^q : \|v\|_1 = 1\}.
\end{equation}
We denote by $\sP^2([q])=\sP(\sP([q]))$ the space of probability measures on $\sP([q])$
endowed with the weak topology.

We will use variables $\nu,\chi$ for elements of $\sP([q])$ and $\pi,\varphi$ for elements of
 $\sP^2([q])$.
Define (recall that $\rho$ denotes the uniform distribution over $[q]$)
\[
  \sP^2_*([q]) = \lt\{
    \pi \in \sP^2([q]) : \int \nu\, \pi(\de \nu) = \rho
  \rt\}.
\]
We can identify elements of $\sP^2_*([q])$ with the laws of belief propagation (BP) messages.
Given a vertex $v$ on a tree $T$, let $x_v\in[q]$, $\nu_{t,v}\in\sP([q])$ be the spin and 
BP message emitted by $v$ (towards a neighbor $w$), under the assumption that 
$x\sim \mu_T$ for $\mu_T$ the Gibbs measure on $T$, see Eq.~\eqref{eq:TreeGibbs},
and $\nu_{t,v}$ is defined recursively by the BP rules \eqref{eq:BP1}, \eqref{eq:BP2}.
Then, it is a simple fact that the joint distribution of
$(x_v,\nu_{t,v})$ takes the form
\begin{align}
  \bbP(x,\de \nu) =  \nu(x) \pi(\de \nu), \;\;\;\; \pi\in\sP^2_*([q])\,.\label{eq:belief_channel}
\end{align}
Note that  the marginal distribution of $x$ is $\rho$ by definition of $\sP^2_*([q])$, 
as it should be and in particular the above joint distribution is normalized correctly. 
In fact this observation is more general, as explained in the next remark.

\begin{remark}[Beliefs, posteriors, noisy channels]\label{remark:beliefs-noisy-channels}
 Given any pair of random variables\footnote{We will always assume $Y$ to take values in 
 a standard Borel space.} $(x,Y)$,
with $x\sim\rho$, if we define the so called `belief' (the posterior of $x$ given $Y$) by 
\[
\nu_Y(x) := \frac{1}{q}\frac{\de P_{Y|X}}{\de P_{Y}}(Y|x), \qquad\qquad P_Y(\,\cdot\,):=\frac{1}{q}\sum_{x'\in[q]}P_{Y|X}(\,\cdot\,|x')\, ,
\]
where the first expression has to be interpreted as a Radon-Nikodym derivative,
then the joint distribution of $(x,\nu_Y)$ has the form \eqref{eq:belief_channel}.
Further $x\to \nu_Y\to Y$ is a Markov chain (as it can be seen by noting that the
conditional distribution of $x$ given $(\nu_Y,Y)$ depends only on $\nu_Y$, and is indeed $\nu_Y$ itself).
Vice versa, given $(x,\nu)$  distributed according to  \eqref{eq:belief_channel}
we can define $Y=\nu$, and the above construction recovers $\nu_Y=\nu$. It is often convenient to think of the probability kernel $P_{Y|x}$ as a noisy communication channel. 
\end{remark}

Define $\pi_0,\pi_1\in\sP_*^2([q])$ by
\begin{align*}
  \pi_0 = \delta(\rho) \qquad\text{and}\qquad 
  \pi_1 = q^{-1} \sum_{x\in [q]} \delta(\delta(x)),
\end{align*}
where $\delta(u)$ is the Dirac delta at point $u$.
\begin{definition}[BP operator]\label{d:bp}
  Recall that $\opsi=q^{-2}\sum_{x,y\in[q]}\psi(x,y)$.
  For $\pi \in \sP^2_*([q])$, sample $D\sim \Pois(\gamma)$ and, independently, i.i.d. $\nu_1,\nu_2,\ldots,\nu_D \sim\pi$.
  Define
  \begin{align*}
    Z(x) = \prod_{i=1}^D \sum_{y\in[q]}\psi(x,y)\nu_i(y), \qquad
    Z = \sum_{x\in[q]} Z(x), \qquad\text{and}\qquad
    \widehat\nu(x) = \fr{Z(x)}{Z}.
  \end{align*}
  Then define $\BP_0\pi \in \sP^2_*([q])$ by
  \[
    \int f(\nu) (\BP_0 \pi)(\de \nu)
    = \bbE \lt[
      \frac{Z}{q\opsi^D} f(\widehat\nu)
    \rt]
  \]
  for all bounded continuous $f:\sP([q])\to\bbR$.
  For $t\in [0,1]$, further define
  \[
    \BP_t \pi = t \pi_1 + (1-t) \BP_0 \pi.
  \]
  This corresponds to the tree recursion where we reveal each spin with probability $t$.
\end{definition}
The mapping $\pi\mapsto \BP_0\pi$ yields the distribution of BP of  
the message at the root $\treeroot$ of a $\Pois(\gamma)$ Galton-Watson tree if the messages
from its children to the root have common distribution $\pi$.
To see this, recall that, for root spin $X$ with children spins $Y_1,\dots,Y_D$, 
\[ \P(X=x)=\frac1q, \qquad \P(Y_i=y|X=x)=\frac{\psi(x,y)}{q\opsi}, \qquad\text{and}\qquad \P(\de\nu_i|Y_i=y) = q\nu_i(y)\pi(\de\nu_i). \]
Thus,
\[ \P(\de\nu_i|X=x) = \frac{\sum_{y\in[q]}\psi(x,y)\nu_i(y)}{\opsi}\pi(\de\nu_i), \]
so
\[ \P(\de\nu_1,\dots,\de\nu_d|D=d) = \frac1q\sum_{x\in[q]}\prod_{i=1}^d\frac{\sum_{y\in[q]}\psi(x,y)\nu_i(y)}{\opsi}\pi(\de\nu_i) = \frac{Z}{q\opsi^d}\prod_{i=1}^d\pi(\de\nu_i). \]
As $\widehat\nu=\P(X\in\, \cdot\,|D,\nu_1,\dots,\nu_D)$, this yields the above expectation defining $\BP_0\pi$. 

Analogously, $\BP_t$ defines the distribution of 
beliefs at the root, when each vertex is observed independently with probability $t$.

Since distributions in $\sP_*^2([q])$ correspond to random posteriors,
they admit a partial ordering known as `Blackwell order' in statistics \cite{blackwell1953equivalent}
and ordering by `physical degradation' in information theory \cite{shannon1958note,bergmans1973random}. 
Informally, $\pi\preceq \varphi$ if $\pi$ is `less informative than' $\varphi$.
\begin{definition}[Blackwell order]\label{d:blackwell}
  For $\pi, \varphi \in \sP^2_*([q])$, we write $\pi \preceq \varphi$ if there exists a coupling of $\nu \sim \pi$ and $\chi \sim \varphi$ such that
  \[
    \bbE[\chi | \nu] = \nu.
  \]
  Equivalently, $\pi \preceq \varphi$ if for every convex $f : \sP([q]) \rightarrow \bbR$,
  \begin{equation}\label{eq:blackwell_convex}
    \int f(\nu)\,\pi(\de \nu)
    \le \int f(\chi)\,\varphi(\de \chi).
  \end{equation}
  Note that $\pi_0 \preceq \pi \preceq \pi_1$ for all $\pi \in \sP^2_*([q])$.
\end{definition}
\begin{remark}(Ordering of noisy channels)\label{remark:blackwell-order-noisy-channels}
Assume that the two belief distributions $\pi$ and $\varphi$ 
arise from noisy channels  $Q_{W|X}$ and $P_{Y|X}$ respectively, as per Remark 
\ref{remark:beliefs-noisy-channels}. Then the Markov property in that
remark immediately implies that $\pi \preceq \varphi$ if and only if
there exists a probability space and random variables $X,Y,W$ such that $X\sim\rho$, 
the conditional distribution of $Y$ given $X$ is $P_{Y|X}$, 
the conditional distribution of $W$ given $X$ is $Q_{W|X}$, and
$X\to Y\to W$ is a Markov chain\footnote{Equivalently, there is a probability kernel $K_{W|Y}$
such that $Q_{W|x}(\,\cdot\,|x)=\int K_{W|Y}(\,\cdot\, |y)\, P_{Y|x}(\de y|x).$}.
\end{remark}

\begin{remark}\label{remark:blackwell-antisymmetry}
If $\pi\preceq \varphi$, and $\varphi\preceq \pi$, then $\pi=\varphi$.
Indeed under the two couplings implied by the Blackwell order, 
$\E[\|\nu-\chi\|^2_2]=\E[\|\chi\|^2]-\E[\|\nu\|^2_2]\ge 0$ and
$\E[\|\chi-\nu\|^2_2]=\E[\|\nu\|^2]-\E[\|\chi\|^2_2]\ge 0$, so $\E[\|\nu-\chi\|^2_2]=0$.
\end{remark}

\begin{remark}\label{remark:blackwell-extremes}
  For any $\pi\in\sP^2_*([q])$, $\pi_0\preceq \pi\preceq \pi_1$.
  Indeed $\pi_0$ is the belief distribution for the noisy channel in which $Y=*$ 
  independently of $x$, and $\pi_1$ is the belief distribution for the noisy channel in which $Y=x$.
\end{remark}
\subsection{Free and known fixed points}\label{subsec:fixed-points}

\begin{remark}[$\BP_t$ respects the Blackwell order] \label{rmk:bp-respects-blackwell}
  If $\pi \preceq \varphi$, then 
$\BP_t \pi \preceq \BP_t \varphi$. This follows from Remarks
\ref{remark:beliefs-noisy-channels} and \ref{remark:blackwell-order-noisy-channels}.
Indeed, if $\varphi$ is the belief distribution corresponding to a noisy channel $P_{Y|X}$, 
then  $\BP_t\varphi$ is the belief distribution corresponding to the 
noisy channel defined as follows.
With probability $t$, $x$ is revealed as is, and with probability $1-t$, sample $D\sim \Pois(\gamma)$ and independently, i.i.d. $x_1,x_2,\ldots,x_D \sim \psi(x_i,x)/(q\opsi)$.
Finally for each $i$, sample independently $Y_i \sim P_{Y|x_i}$.
Thus, with probability $t$, we reveal $x$ as is, and with probability $1-t$, we reveal 
$(D,(Y_1,Y_2,\ldots,Y_D))$. It is now clear that the noisy channels 
corresponding to $\BP_t\varphi$ and $\BP_t\pi$ can be coupled as per
Remark \ref{remark:blackwell-order-noisy-channels}.
\end{remark}

Further $\BP_t:\sP^2_*([q])\to\sP^2_*([q])$ is continuous in the topology of weak convergence.

By Remark \ref{remark:blackwell-extremes}, we have 
$\pi_0\preceq \BP_t\pi_0$ and $\pi_1\succeq \BP_t\pi_1$.
Thus the sequences $((\BP_t)^k \pi_0 : k\ge 0)$ and $((\BP_t)^k \pi_1 : k\ge 0)$ are 
respectively increasing and decreasing in the Blackwell order, and we can define their 
limits in the weak topology\footnote{Indeed, subsequential limits exist by Prokhorov's theorem,
and given any two subsequential limits $\varphi_1$ and $\varphi_2$, 
we have $\varphi_1\preceq \varphi_2$ and $\varphi_2\preceq \varphi_1$, so $\varphi_1=\varphi_2$ by Remark 
\ref{remark:blackwell-antisymmetry}.}.
\begin{align*}
  \pi_\free(t) = \lim_{k\to\infty} (\BP_t)^k \pi_0 \qquad\text{and}\qquad
  \pi_\known(t) = \lim_{k\to\infty} (\BP_t)^k \pi_1.
\end{align*}
These are fixed points of $\BP_t$.
For clarity, the finite-depth laws corresponding to \eqref{eq:tree_correlation}
are $(\BP_t)^\ell\pi_0$ when only the vertices in $V_{\ell-1}$ are pinned,
and $(\BP_t)^\ell\pi_1$ when level $\ell$ is also revealed. Thus, for $\ell\geq1$,
\begin{equation}\label{eq:tree_correlation_BP}
  \rI_\infty(\ell,t)
  =\int\ent(\nu)\,((\BP_t)^\ell\pi_0)(\de\nu)
   -\int\ent(\nu)\,((\BP_t)^\ell\pi_1)(\de\nu).
\end{equation}
Continuity of $\ent$ gives \eqref{eq:KL_free_known} by taking $\ell\to\infty$.
\begin{lemma}\label{l:free-known-properties}
  Any fixed point $\pi$ of $\BP_t$ satisfies $\pi_\free(t) \preceq \pi \preceq \pi_\known(t)$.
  The functions $t\mapsto \pi_\free(t)$ and $t\mapsto 
  \pi_\known(t)$ are non-decreasing in the Blackwell order and have at most countably many discontinuities.
  Finally, $\pi_\free(t)$ is left-continuous on $(0,1]$, and $\pi_\known(t)$ is right-continuous on $[0,1)$.
\end{lemma}
\begin{proof}
  Since $\BP_t$ respects the Blackwell order, $(\BP_t)^k \pi_0 \preceq (\BP_t)^k \pi \preceq (\BP_t)^k \pi_1$ for all $k$.
  Sending $k\to\infty$ proves $\pi_\free(t) \preceq \pi \preceq \pi_\known(t)$ for any fixed point $\pi$.
  The functions $t\mapsto \pi_\free(t)$ and $t\mapsto 
  \pi_\known(t)$ are non-decreasing because $\BP_t \pi \preceq \BP_{t'} \pi$ for all $t \le t'$
  (which in turn holds because $\pi_1\succeq\pi$ for all $\pi\in\sP^2_*([q])$).
  
  To prove continuity, define
  \[
    M(\pi) = \int \|\nu\|^2_2 \,\pi(\de \nu).
  \]
  Note that if $\pi \preceq \varphi$ and $\pi \neq \varphi$, then for the coupling of $\nu \sim \pi$ and $\chi \sim \varphi$ as in \cref{d:blackwell},
  \[
    M(\varphi) - M(\pi) = \bbE \lt[\|\nu - \chi\|^2_2 \rt] > 0.
  \]
  Thus, the function $t \mapsto M(\pi_\free(t))$ is discontinuous at each discontinuity of $\pi_\free$.
  However, this function is bounded and nondecreasing, so it has at most countably many discontinuities.
  Thus $\pi_\free$, and similarly $\pi_\known$, has at most countably many discontinuities.

  Finally, consider $t_k\uparrow t$ and set $\pi_\free(t-) = \lim_{k\to\infty} \pi_\free(t_k)$.
  Since $\pi_\free(t)$ is increasing, $\pi_\free(t-) \preceq \pi_\free(t)$.
  Continuity of $(t,\pi) \mapsto \BP_t \pi$ then implies
  \[
    \BP_t \pi_\free(t-)
    = \lim_{k\to\infty} \BP_{t_k} \pi_\free(t_k)
    = \lim_{k\to\infty} \pi_\free(t_k)
    = \pi_\free(t-).
  \]
  But $\pi_\free(t)$ is the least fixed point of $\BP_t$, so $\pi_\free(t-) = \pi_\free(t)$.
  Right-continuity of $\pi_\known$ is proved similarly.
\end{proof}

For $t\in [0,1)$, we write $\pi_\free(t+) = \lim_{t_k \downarrow t} \pi_\free(t_k)$, and say $t$ is a right-continuity point of $\pi_\free$ if $\pi_\free(t) = \pi_\free(t+)$.

\subsection{Bethe free energy}

\begin{definition}[Bethe free energy]\label{def:bethe-free-energy}
  Let $\Lambda(x) = x\log x$, with $\Lambda(0) = 0$.
  For $\pi \in \sP^2_*([q])$, let $D\sim\Pois(\gamma)$ and independently, 
  $\nu_i \sim_{i.i.d.} \pi$. Define
\begin{align*}
  Z_v(x) &:= \prod_{i=1}^D \sum_{x_i\in[q]}  \frac{\psi(x,x_i)}{\opsi} \nu_i(x_i)\, ,\;\;\;\;
  Z_v:= \sum_{x\in[q]} Z_v(x)\, ,\\
  Z_e &:=  \sum_{x_1,x_2\in[q]}  \frac{\psi(x_1,x_2)}{\opsi} \nu_1(x_1) \nu_2(x_2)\, .
\end{align*} 
  For $t \in [0,1]$ then define
  \begin{align*}
    \sB_t(\pi)
    &= \frac{1}{q}\bbE\Big\{
        (1-t) \Lambda(Z_v) + t\sum_{x\in[q]} \Lambda(Z_v(x))
    \Big\}
    - \frac{\gamma}{2} \bbE\lt[
        \Lambda(Z_e)
    \rt]+\frac{\gamma}{2}\log\opsi\, .
  \end{align*}
\end{definition}
For $\nu\in\sP([q])$, write $\ent(\nu)=-\sum_{x\in[q]}\nu(x)\log\nu(x)$.
We will use the identity
\begin{align}\label{e:bethe-free-energy-identity}
  \sB_t(\pi) = \sB_0(\pi) - t\int \ent(\nu)\,(\BP_0\pi)(\de\nu),
\end{align}
which has the following consequence.
\begin{fact}\label{f:bethe-free-energy-difference}
For any $0\le s\le t\le 1$
\begin{align}
0\ge  \sup_{\pi\in\sP_*^{2}([q])} \sB_t(\pi) -  
\sup_{\pi\in\sP_*^{2}([q])}\sB_s(\pi) \ge -(t-s)\log q \, .
\end{align}
\end{fact}
\begin{proof}
  By Eq.~\eqref{e:bethe-free-energy-identity}, 
  $0\ge  \sB_t(\pi) -  \sB_s(\pi) \ge -(t-s)\log q$ for any fixed $\pi$, whence the claim follows.
\end{proof}

Let $\sP^{2,\pm}([q])$ be the space of finite signed measures on $\sP([q])$.
For $\pi, \varphi \in \sP^{2,\pm}([q])$, write (recall that $\Lambda(x) = x \log x$, 
extended by continuity to $x=0$)
\begin{equation}\label{e:phi-definition}
  \Phi(\pi,\varphi)
  = \iint \Lambda(\nu^\top\psi\chi)\,
  \pi(\de\nu)
  \varphi(\de\chi).
\end{equation}
We denote by $\sP^{2,\pm}_*([q]) \subseteq \sP^{2,\pm}([q])$ the set of signed measures $\eta$ with
$ \int \nu \,\eta(\de \nu) = 0$. 
\begin{proposition}\label{p:bethe-first-variation}
  For $\pi\in\sP_*^{2}([q])$ and $\eta\in\sP^{2,\pm}_*([q])$ with $\int \eta(\de \nu) = 0$, the Gateaux derivative 
  of $\sB_t$ at $\pi$ in the direction $\eta$ is given by
  \begin{equation}\label{e:bethe-first-variation}
    D\sB_t(\pi)[\eta]
    = \fr{\gamma}{\opsi}
    \Phi(\eta,\BP_t\pi-\pi).
  \end{equation}
\end{proposition}
\begin{proof}
  Without loss of generality, we can assume $|\eta|(\sP([q])) \leq 1$. For $z\in\bbR$, set
  \[
   \pi_z=\pi+z\eta.
  \]
  Let $V_t(\pi)$ be the vertex contribution in \cref{def:bethe-free-energy}:
  \[
    V_t(\pi)=\frac1q\E\left[(1-t)\Lambda(Z_v)+t\sum_x\Lambda(Z_v(x))\right].
  \]
  Since $\E[Z_e]=1$ and $\Lambda(u/\opsi)=\Lambda(u)/\opsi-(u/\opsi)\log\opsi$,
  \[
    \sB_t(\pi)=V_t(\pi)-\frac{\gamma}{2\opsi}\Phi(\pi,\pi)+\gamma\log\opsi.
  \]
 Let
  \[ f_d(\nu_1,\dots,\nu_d)=(1-t)\Lambda(Z_v)+t\sum_{x\in[q]}\Lambda(Z_v(x)), \]
  supposing $D=d$  and viewing $Z_v$ and $Z_v(x)$ as functions of $\nu_1,\dots,\nu_d$, so that
  \begin{align*}
    V_t(\pi_z)&=\frac{1}{q}\sum_{d\geq0}\P(D=d)\int f_d(\nu_1,\dots,\nu_d)\,\de\pi_z^{\otimes d}.
  \end{align*}
  By symmetry, for $d\geq1$
  \begin{align*}
    \frac{\de}{\de z}\int f_d\,\de\pi_z^{\otimes d}
    &=d\int f_d(\nu_1,\ldots,\nu_{d-1},\chi)\,
      \eta(\de\chi)\prod_{i=1}^{d-1}\pi_z(\de\nu_i).
  \end{align*}
  Since
  \[ \abs{\eta}(\sP([q]))\leq1, \qquad 0\leq Z_v(x)\leq\opsi^{-d}, \qquad\text{and}\qquad 0\leq Z_v\leq q\opsi^{-d}, \]
  setting $C_d=q\opsi^{-d}(1+\log q+d|\log\opsi|)$ gives
  \[
    \|f_d\|_\infty\leq C_d,\qquad
    \left|\frac{\de}{\de z}\int f_d\,\de\pi_z^{\otimes d}\right|\leq dC_d,
    \qquad\text{and}\qquad \sum_{d=1}^\infty\frac{dC_d\,\P(D=d)}q<\infty.
  \]
  Thus, we may differentiate each summand of $V_t(\pi_z)$ separately.
   Using the identity $d\P(D=d)=\gamma\P(D=d-1)$, we get
  \begin{align*}
    \left.\frac{\de}{\de z}V_t(\pi_z)\right|_{z=0}
    &= \sum_{d=1}^\infty \frac{d\P(D=d)}{q}\int f_d(\nu_1,\dots,\nu_{d-1},\chi)\eta(\de\chi)\prod_{i=1}^{d-1}\pi(\de\nu_i) \\
    &= \sum_{d=0}^\infty \frac{\gamma\P(D=d)}{q}\int f_{d+1}(\nu_1,\dots,\nu_d,\chi)\eta(\de\chi)\prod_{i=1}^{d}\pi(\de\nu_i) \\
    &=\frac{\gamma(1-t)}q\E\left[
      \int\Lambda(Z_v b_\chi)\,\eta(\de\chi)\right]
      +\frac{\gamma t}q\E\left[
      \sum_x\int\Lambda(Z_v(x)a_\chi(x))\,\eta(\de\chi)\right],
  \end{align*}
  where for arbitrary $\chi$, we set
  \begin{align*}
    a_\chi(x)=\sum_y\frac{\psi(x,y)}{\opsi}\chi(y)\qquad\text{and}\qquad
    b_\chi&=\sum_x\widehat\nu(x)a_\chi(x)=\frac{\widehat\nu^\top\psi\chi}{\opsi}.
  \end{align*}
  and $\widehat\nu(x):=Z_v(x)/Z_v$.
  
  Recalling $\int\chi\,\eta(\de\chi)=0$,
  \[
    \int a_\chi(x)\,\eta(\de\chi)=0\qquad\text{and}\qquad
    \int b_\chi\,\eta(\de\chi)=0.
  \]
  Consequently, using $\Lambda(ab)=b\Lambda(a)+a\Lambda(b)$ for $a,b\geq0$,
  \begin{align*}
    \int\Lambda(Z_v b_\chi)\,\eta(\de\chi)
    &=\Lambda(Z_v)\int b_\chi\,\eta(\de\chi)
      +Z_v\int\Lambda(b_\chi)\,\eta(\de\chi) \\
      &=Z_v\int\Lambda(b_\chi)\,\eta(\de\chi),\\
    \int\Lambda(Z_v(x)a_\chi(x))\,\eta(\de\chi)
    &=\Lambda(Z_v(x))\int a_\chi(x)\,\eta(\de\chi)
      +Z_v(x)\int\Lambda(a_\chi(x))\,\eta(\de\chi)\\
    &=Z_v(x)\int\Lambda(a_\chi(x))\,\eta(\de\chi).
  \end{align*}
  For the first term, by definition of $\BP_0$ and the zero first moment of $\eta$, we have
  \begin{align*}
    \E\left[\frac{Z_v}q\int\Lambda(b_\chi)\,\eta(\de\chi)\right]
    &=\iint\Lambda\left(\frac{\nu^\top\psi\chi}{\opsi}\right)(\BP_0\pi)(\de\nu)\eta(\de\chi)\\
    &=\frac1{\opsi}\Phi(\BP_0\pi,\eta).
  \end{align*}
  Also note that
  \[ \E[Z_v(x)\mid D]
    =\left(\sum_y\frac{\psi(x,y)}{\opsi}\int\nu(y)\,\pi(\de\nu)\right)^D
    =\left(\frac1{q\opsi}\sum_y\psi(x,y)\right)^D=1. \]
  Thus, conditioning on $D$ and again using the zero first moment of $\eta$, the second term is given by
  \begin{align*}
    \E\left[\frac1q\sum_x Z_v(x)\int\Lambda(a_\chi(x))\,\eta(\de\chi)\right]
    &=\frac1q\sum_x\int\Lambda(a_\chi(x))\,\eta(\de\chi)
      =\frac1{\opsi}\Phi(\pi_1,\eta).
  \end{align*}
  Combining,
  \[
    \left.\frac{\de}{\de z}V_t(\pi_z)\right|_{z=0}
    =\frac{\gamma}{\opsi}\bigl[(1-t)\Phi(\BP_0\pi,\eta)+t\Phi(\pi_1,\eta)\bigr]
    =\frac{\gamma}{\opsi}\Phi(\BP_t\pi,\eta).
  \]

  Symmetry of $\psi$ gives
  \[
    \Phi(\pi_z,\pi_z)=\Phi(\pi,\pi)+2z\Phi(\pi,\eta)+z^2\Phi(\eta,\eta),
  \]
  and hence
  \begin{equation*}
    \left.\frac{\de}{\de z}\sB_t(\pi_z)\right|_{z=0}
    =\frac{\gamma}{\opsi}\Phi(\BP_t\pi-\pi,\eta)
    . \qedhere
  \end{equation*}
\end{proof}

\begin{proposition}\label{p:bethe-maximizers-bp-fixed-points}
  Assume $\langle v,\psi v\rangle<0$ for every nonzero $v\perp\vone$.
  For any $t\in [0,1]$, any local maximizer $\pi \in \sP^2_*([q])$ of $\sB_t$ satisfies $\BP_t \pi = \pi$.
\end{proposition}
\begin{proof}
  We set $\eta = \BP_t\pi-\pi$, and $\pi_z=\pi+z\eta=z\BP_t\pi+(1-z)\pi$, $z\in [0,1]$. 
  By \cref{p:bethe-first-variation}
  \begin{equation*}
    \left.\frac{\de}{\de z}\sB_t(\pi_z)\right|_{z=0}
    =\frac{\gamma}{\opsi}\Phi(\BP_t\pi-\pi,\eta) = \frac{\gamma}{\opsi}\Phi(\eta,\eta)
    .
  \end{equation*}

  The proposition follows by showing that $\Phi(\eta,\eta)>0$ if $\eta\neq0$.
  Let $J=\vone\vone^\top$.
  Note that $(J-\psi)\vone=q(1-\opsi)\vone$.
  For nonzero $v\perp\vone$, by our concavity hypothesis,
  \[
    v^\top(J-\psi)v=-v^\top\psi v>0.
  \]
  Since $0<\opsi\leq1$, this implies $\Xi=(J-\psi)^{1/2}$ exists and is injective on $\sP([q])$.
  For $\nu,\chi\in\sP([q])$, we have $1-\nu^\top\psi\chi=(\Xi\nu)^\top(\Xi\chi)$.
  We use the power series
  \[
    \Lambda(a)=a-1+\sum_{k=2}^\infty\frac{(1-a)^k}{k(k-1)}
  \]
  for $a\in[0,1]$, which uniformly converges.
  Since $\eta$ has zero total mass and zero first moment, the affine terms vanish, giving
  \begin{equation*}
  \begin{split}
    \Phi(\eta,\eta)
    &=\sum_{k=2}^\infty\frac{1}{k(k-1)}\iint\paren{(\Xi\nu)^\top(\Xi\chi)}^k\eta(\de\nu)\eta(\de\chi)
    \\ &=\sum_{k=2}^\infty\frac1{k(k-1)}\sum_{i_1,\dots,i_k=1}^q\paren{\int\prod_{j=1}^k(\Xi\nu)_{i_j}\eta(\de\nu)}^2
    \\ &=\sum_{k=2}^\infty\frac1{k(k-1)}
      \left\|\int(\Xi\nu)^{\otimes k}\,\eta(\de\nu)\right\|_2^2
    \\ &\geq0.
  \end{split}
  \end{equation*}
  If equality holds, then for all $k\geq0$,
  \[
    \int w^{\otimes k}\,(\Xi_\#\eta)(\de w)=0;
  \]
  the $k=0$ and $k=1$ cases follow from the zero total mass and zero first moment of $\eta$.
  Polynomials are dense in the set of continuous functions on the compact set $\Xi(\sP([q]))$, so $\Xi_\#\eta=0$, and so by injectivity of $\Xi$ on the simplex, $\eta=0$.
  Thus for $\eta\neq0$, we have $\Phi(\eta,\eta)>0$, as  desired.
\end{proof}

\section{Proof of \texorpdfstring{\cref{thm:failure}}{Theorem 2}}
\label{sec:proof_failure}

In this section we prove \cref{thm:failure} by using 
\cref{t:reconstruction-implies-free-suboptimal},
whose proof is deferred to the next section.

Recall the two entropy profiles of \eqref{eq:entropy_profiles}.
In the next subsection, we characterize the asymptotics of these profiles.
In the following subsection, we use these results to prove \cref{thm:failure}.

\subsection{Characterization of the entropy profiles}

\begin{proposition}\label{prop:entropy_excess_exact}
  Assume \cref{condition:second_moment}. For every fixed $\ell\geq0$,
  we have 
  \begin{align}
    \lim_{N\to\infty}\frac1N\sum_{i=1}^N \oh_i
      &= \int_0^1 \int_{\sP([q])}\ent(\nu)\,\pi_{\ell,t}(\de\nu)\,\de t,
      \qquad \pi_{\ell,t}:=\BP_0((\BP_t)^\ell\pi_0),\label{eq:oh_limit}\\
    \lim_{N\to\infty}\frac1N\sum_{i=1}^N \uh_i
      &= \sB_0(\pi_0)-\sB_1(\pi_1).\label{eq:uh_limit}
  \end{align}
\end{proposition}
\begin{proof}
  Throughout the proof, we omit writing explicitly the indicator $\1{Z_G>0}$:
  it will be understood that the entropies and $\log Z_G$ are set to zero on $\{Z_G=0\}$.
 
  \noindent\emph{Proof of \cref{eq:oh_limit}.} Give the vertices independent uniform priorities $U_r$ and set
  $R_r=\{v\in\Ball(r,\ell):U_v<U_r\}$. On the event that
  $\Ball(r,\ell+1)$ is a tree, the local marginal comparison in
  \cref{proposition:1_2_combined}, leaf marginalization, and conditional
  entropy continuity \eqref{eq:conditional_entropy_continuity} replace
  $H_\mu(X_r\mid X_{R_r})$ by the corresponding free tree-ball entropy
  with $o_N(1)$ error in expectation, uniformly in the pins. The complement
  contributes $o_N(1)$ because the entropies are bounded by $\log q$.
  The resulting function of the marked ball is bounded and local, so
  \cref{lemma:local_coupling} gives
  \begin{equation}\label{eq:local_entropy_average}
    \plim_{N\to\infty}\frac1N\sum_{r=1}^N H_\mu(X_r\mid X_{R_r})
    =\int_0^1 H_\ell(t)\,\de t.
  \end{equation}
  This convergence also holds in $L^1$, since the averages are bounded by
  $\log q$. Conditioning on $U_\treeroot=t$ gives independent
  $\Bern(t)$ pins at the non-root vertices of $T_\ell$. Their root
  posterior law is $\pi_{\ell,t}=\BP_0((\BP_t)^\ell\pi_0)$, so
  $H_\ell(t)=\int \ent(\nu)\,\pi_{\ell,t}(\de\nu)$.
  Indeed, a leaf pinned with probability $t$ has belief law
  $(1-t)\pi_0+t\pi_1=\BP_t\pi_0$; propagating these messages to the unpinned root
  gives the stated exponent $\ell$. For $\ell=0$, $\BP_0\pi_0=\pi_0$; use the
  same marginal comparison on a radius-one ball. By vertex exchangeability,
  the average in \eqref{eq:local_entropy_average} has the same distribution
  as $N^{-1}\sum_i H_\mu(X_i\mid X_{[i-1]\cap\Ball(i,\ell)})$.
  Taking expectations proves \eqref{eq:oh_limit}.
  \vspace{0.1cm}

\noindent\emph{Proof of \cref{eq:uh_limit}.}
  Direct substitution into \cref{def:bethe-free-energy} gives
  \begin{align}\label{eq:B0-B1}
    \sB_0(\pi_0)=\log q+\frac\gamma2\log\opsi,
    \qquad
    \sB_1(\pi_1)=\frac{\gamma}{2q^2\opsi}\sum_{x,y\in[q]}\Lambda(\psi(x,y))\, .
  \end{align}
  On the other hand, by the entropy chain rule 
\begin{align}
  \sum_{i=1}^N\uh_i&=\E_G\bracket{\1{Z_G>0}H(\mu)}\, .
\end{align}
It therefore suffices to show that
$\plim_{N\to\infty}H(\mu)/N=\sB_0(\pi_0)-\sB_1(\pi_1)$, since $H(\mu)/N$ is non-negative and bounded by $\log q$.

Defining the bounded function $g(x,y)=\log\psi(x,y)$ when $\psi(x,y)>0$ and $g(x,y)=0$ otherwise,
we have
  \[
      H(\mu)=\log Z_G-\frac12\sum_r\sum_{v\in N(r)}\E_\mu g(X_r,X_v).
  \]
  By \cref{proposition:1_2_combined,lemma:local_coupling},
  \[
      \plim_{N\to\infty}\frac1{2N}\sum_r\sum_{v\in N(r)}\E_\mu g(X_r,X_v)
      =\frac{\gamma}{2q^2\opsi}\sum_{a,b}\psi(a,b)g(a,b).
  \]
Comparison with \eqref{eq:B0-B1} implies that it is sufficient to prove that
\[
  \plim_{N\to\infty}\frac1N\log Z_G=\log q+\frac\gamma2\log\opsi.
\]
We use an annealed estimate to prove this limit.

  For $G\sim\mc G(N,\gamma/N)$, a straightforward first moment calculation (see e.g. \cite{dembo2013factor})
  yields
  \begin{align}\nonumber
      \lim_{N\to\infty}\frac{1}{N}\log \E[Z_G;\Omega_\delta]&=
      \lim_{N\to\infty}\frac{1}{N}\log \E[Z_{G,\mathrm{bal},\eps};\Omega_\delta]\\
      &=
      \log q+\frac{\gamma }{2}\log\opsi +\Delta_{\eps}\,.\label{eq:annealed_free_energy}
  \end{align}
  where the first equality follows from \cref{condition:second_moment}\ref{item:condition_balance},
  for any $\eps>0$,
  and the second is an explicit calculation \cite{dembo2013factor}, with $\Delta_{\eps}\to 0$ as $\eps\to 0$.
  Markov's inequality gives the upper bound $\plim\sup_NN^{-1}\log Z_G\leq\log q+\frac\gamma2\log\opsi$
    and
  \cref{condition:second_moment}\ref{item:condition_lower_tail} gives the matching lower bound.
\end{proof}

Next we need a lemma giving the supremum of the Bethe entropy 
at $t=0$ and $t=1$.
\begin{lemma}\label{lemma:ExtremeOfEntropy}
Assume \cref{condition:second_moment}, $\psi>0$, and 
$\langle v,\psi v\rangle<0$ for every nonzero $v\perp\vone$.
Then
\begin{align}
  \max_{\pi\in\sP^2_*([q])}\sB_0(\pi) &=
  \sB_0(\pi_0) = \log q+\frac\gamma2\log\opsi,
  \label{eq:ExtremeOfEntropy-t0}\\
  \max_{\pi\in\sP^2_*([q])}\sB_1(\pi) &=
  \sB_1(\pi_1) =
   \frac{\gamma}{2q^2\opsi}\sum_{x,y}\Lambda(\psi(x,y)).
  \label{eq:ExtremeOfEntropy-t1}
\end{align}
\end{lemma}
\begin{proof}
Note first of all that maximizers exist because 
$\pi\mapsto\sB_t(\pi)$ is continuous in the weak topology
and $\sP^2_*([q])$ is sequentially compact by Prokhorov's theorem.

Equation \eqref{eq:ExtremeOfEntropy-t1}  follows from 
\cref{p:bethe-maximizers-bp-fixed-points}. 
This implies that every maximizer $\pi_*$ is  a fixed point of 
$\BP_1$, hence equals $\pi_1$, and direct substitution 
gives the displayed value.
  
The proof of Eq.~\eqref{eq:ExtremeOfEntropy-t0}
follows from showing that
\begin{align}
  \lim_{N\to\infty}\frac{1}{N}\E\log Z_G&=\log q+\frac{\gamma}{2}
  \log\opsi\, ,\label{eq:LogZ-limit-1}\\
  \lim_{N\to\infty}\frac{1}{N}\E\log Z_G&\ge\max_{\pi\in\sP^2_*([q])}\sB_0(\pi) \, .\label{eq:LogZ-limit-2}
\end{align}
Indeed, this implies 
$\max_{\pi\in\sP^2_*([q])}\sB_0(\pi) \le \sB_0(\pi_0)$ 
and the reverse inequality is trivial.

Equation \eqref{eq:LogZ-limit-1} follows from 
the annealed estimate explained in the proof of 
\cref{prop:entropy_excess_exact}. Note that the
argument there gives a limit in probability, not in expectation.
However, since $\psi_{\min}=\min_{x,y}\psi(x,y)>0$,
$\log q+(|E(G)|/N)\log\psi_{\min}\le N^{-1}\log Z_G\le \log q$,
and the limit in expectation follows from dominated convergence.

Equation \eqref{eq:LogZ-limit-2}  follows from 
\cite[Corollary 3.40]{coja2018information},
To pass to the ordered multigraph model of
 \cite[Definition 2.5]{coja2018information}, first couple the
  edge count to $m=\lfloor\gamma N/2\rfloor$; the expected number of inserted or deleted edges is $O(\sqrt N)$. Then allow loops and repeated edges, requiring $O(1)$ replacements in expectation. Each edge change alters $\log Z$ by $O_\psi(1)$, so this model has the same limiting free energy.
  The hypotheses SYM and BAL of \cite{coja2018information} follow from the row sums and concavity; POS follows from
   $J-\psi\succeq0$, where $J=\vone\vone^\top$, since 
   $(1-\nu^\top\psi\chi)^k$ is a positive semidefinite kernel 
   for every $k\ge2$.
\end{proof}

\begin{lemma}\label{c:reconstruction-implies-entropy-excess}
  Assume \cref{condition:second_moment}, $\psi>0$, and $\langle v,\psi v\rangle<0$ for every nonzero $v\perp\vone$.
  If there exists a right-continuity point $t$ of $\pi_\free$ 
  such that $\pi_\free(t) \neq \pi_\known(t)$, then 
  there exists $\eps>0$ such that, for all $\ell\ge 0$
  (letting $\pi_{\ell,t}=\BP_0\BP^{\ell}_t\pi_0$, as in the statement
  of Proposition \ref{prop:entropy_excess_exact})
  \begin{align}\label{eq:reconstruction-implies-entropy-excess}
    \int_0^1 \int_{\sP([q])}\ent(\nu)\,\pi_{\ell,t}(\de\nu)\,\de t
    \ge \sB_0(\pi_0)-\sB_1(\pi_1)+\eps\, .
   \end{align}
\end{lemma}
\begin{proof}
  Define
  \begin{align*}
    F(s) &= \max_{\pi\in\sP^2_*([q])}\sB_s(\pi)\, .
  \end{align*}
  Note that, by the monotonicity of $\BP^{\ell}_t\pi_0$ discussed in \cref{subsec:fixed-points}, we have 
  \[
  \int \ent(\nu)\,(\BP_0\pi_\free(t))(\de\nu)\le \int_{\sP([q])}
  \ent(\nu)\,\pi_{\ell,t}(\de\nu).
  \]
  Further, by \cref{lemma:ExtremeOfEntropy}, we have
   $F(1) = \sB_1(\pi_1)$, $F(0) = \sB_0(\pi_0)$,
   and therefore, to prove Eq.~\eqref{eq:reconstruction-implies-entropy-excess} 
   is equivalent to
   \begin{align}\label{eq:reconstruction-implies-entropy-excess-2}
    \int_0^1  \int \ent(\nu)\,(\BP_0\pi_\free(t))(\de\nu) \,\de t
    +\big(F(1)-F(0)\big)\ge \eps\, .
   \end{align}

  Since $s\mapsto \sB_s(\pi)$ is affine and $\log q$-Lipschitz, 
  $F$ is convex and $\log q$-Lipschitz.
  Thus $F$ is differentiable at all but countably many $s\in (0,1)$.
  At one of these differentiability points $s$, let 
  $\pi_\bayes(s)$ maximize $\sB_s$ 
  (maximizers exist as discussed in the proof of \cref{lemma:ExtremeOfEntropy}).
  By \cref{p:bethe-maximizers-bp-fixed-points}, $\pi_\bayes(s) = \BP_s\pi_\bayes(s)$.
  Then
  \begin{equation}\label{e:F-deriv}
    -F'(s) = \int \ent(\nu)\,(\BP_0\pi_\bayes(s))(\de\nu)
    \le \int \ent(\nu)\,(\BP_0\pi_\free(s))(\de\nu)\, ,
  \end{equation}
  where we use $\pi_\free(s) \preceq \pi_\bayes(s)$.
In order to prove Eq.~\eqref{eq:reconstruction-implies-entropy-excess-2}, 
it is sufficient to prove that the last inequality is strict for a set of $s$
of positive measure.
  
  If $\pi_\free(s) \neq \pi_\bayes(s)$, since $\pi_\free(s)$ and $\pi_\bayes(s)$
   are both fixed points of $\BP_s$, we have
  \[
    \BP_0\pi_\free(s) \neq \BP_0\pi_\bayes(s).
  \]
  As $H$ is strictly concave, the inequality in \eqref{e:F-deriv} is strict for such
   $s$.
  By \cref{t:reconstruction-implies-free-suboptimal}, this holds on a set of 
  positive measure, thus completing the proof.
\end{proof}

\subsection{Completing the proof of \texorpdfstring{\cref{thm:failure}}{Theorem 2}}

By the chain rule for KL divergence, see Eq.~\eqref{eq:KL_chain_ruleExp},
we have
\begin{align}
    \lim_{N\to\infty}\frac1N\E_G\bracket{\1{Z_G>0}D(\mu\Vert \hmu^{(\ell)})}
   &=\lim_{N\to\infty}\frac1N\sum_{i=1}^N(\oh_i-\uh_i)\\
   &\stackrel{(a)}{=}
   \int_0^1 \int_{\sP([q])}\ent(\nu)\,\pi_{\ell,t}(\de\nu)\,\de t
   -\sB_0(\pi_0)+\sB_1(\pi_1)\\
   & \stackrel{(b)}{\ge}\eps>0,
\end{align}
where in $(a)$ we used Proposition \ref{prop:entropy_excess_exact} and $(b)$ we used 
\cref{c:reconstruction-implies-entropy-excess}.

\section{Proof of \cref{t:reconstruction-implies-free-suboptimal}}
\label{sec:reconstruction-implies-free-suboptimal}

\subsection{Blackwell domination with gap}

Recall that $\rho$ denotes the uniform distribution on $[q]$, and define
\begin{equation}\label{e:g-definition}
  \sG = \Big\{
    \text{concave functions $g : \sP([q]) \rightarrow \bbR$ with $g(\rho) = 1$, $g(\delta(x)) = 0$ for all $x\in [q]$}
  \Big\}.
\end{equation} 
A key step in the proof is the following proposition.
\begin{proposition}\label{p:domination}
  Suppose $0\le t < r < 1$, $\pi = \BP_t \pi$, $\varphi = \BP_r \varphi$, and $\pi \preceq \varphi$.
  Then, 
  \begin{equation}\label{e:domination}
    \inf_{g\in \sG} \lt\{\int g \,\de \pi - \int g \,\de \varphi\rt\} \ge (r - t) e^{-\gamma}.
  \end{equation}
\end{proposition}
  The left-hand side of \eqref{e:domination} quantifies how much $\varphi$ 
  Blackwell dominates $\pi$, and \cref{p:domination} establishes that a fixed point 
  $\varphi$ of $\BP_r$ cannot `barely dominate' a fixed point $\pi$ of $\BP_t$ (for $r>t$).

Before proving \cref{p:domination}, we state a simple fact that will be of use in what follows.
\begin{fact}\label{f:bp-unif}
  For all $\pi \in \sP^2_*([q])$ and $t\in [0,1]$, $(\BP_t \pi)(\{\rho\}) \ge (1-t) e^{-\gamma}$.
\end{fact}
\begin{proof}
  In \cref{d:bp}, if $D=0$ then $\widehat\nu = \rho$ and $Z/(q\opsi^D)=1$, and this occurs with probability $e^{-\gamma}$.
  Thus $(\BP_0 \pi)(\{\rho\}) \ge e^{-\gamma}$.
  Since $\BP_t \pi = t \pi_1 + (1-t) \BP_0 \pi$, the result follows.
\end{proof}

\begin{proof}[Proof of \cref{p:domination}]
  Fix $g\in \sG$.  We claim that, for all $\nu \in \sP([q])$, we have $0\le g(\nu) \le q$.
  Indeed, concavity and $g(\delta(x)) = 0$ implies $g(\nu) \ge 0$.
  Since for each $\nu \in \sP([q])$ we can find $\chi \in \sP([q])$ such that
  \[
    \rho = \frac{1}{q} \nu + \frac{q-1}{q} \chi,
  \]
  we have
  \[
    1 = g(\rho)
    \ge \frac{1}{q} g(\nu) + \frac{q-1}{q} g(\chi)
    \ge \frac{1}{q} g(\nu),
  \]
  and thus $g(\nu) \le q$.

  Monotonicity of $\BP_r$ gives
  \[
    \varphi
    = \BP_r \varphi
    \succeq \BP_r \pi
    = r \pi_1 + (1-r) \BP_0 \pi
    = \fr{r-t}{1-t} \pi_1 + \fr{1-r}{1-t} \pi.
  \]
  Since $g\in \sG$ is concave and $g(\delta(x)) = 0$ for all $x\in [q]$,
  \[
    \int g\,\de\varphi
    \le \fr{r-t}{1-t} \int g\,\de \pi_1 + \fr{1-r}{1-t}\int g\,\de\pi
    = \fr{1-r}{1-t}\int g\,\de\pi.
  \]
  Since $\pi$ is a fixed point of $\BP_t$, \cref{f:bp-unif} implies $\pi(\{\rho\}) \ge (1-t) e^{-\gamma}$.
  Also recall $g \ge 0$ and $g(\rho) = 1$. 
  Thus
  \[
    \int g\,\de\pi-\int g\,\de\varphi
    \ge \fr{r-t}{1-t}\int g\,\de\pi
    \ge \fr{r-t}{1-t} g(\rho) \pi(\{\rho\})
    \ge (r-t) e^{-\gamma}.
  \]
  Taking the infimum over $g\in \sG$ proves the proposition.
\end{proof}
The next lemma implies that, if $t<r<1$, and $r$ is sufficiently close to $1$,
then the corresponding BP fixed points
must be ordered (in the `natural' direction.)
\begin{lemma}\label{l:domination-before-1}
  If $0\le t < 1$, $t_+(\gamma):=1 - (1-t) e^{-\gamma} \le r \le 1$
  (note that $t_+(\gamma)\ge t$), and $\pi = \BP_t \pi$, $\varphi = \BP_r \varphi$, 
  then $\pi \preceq \varphi$.
\end{lemma}
\begin{proof}
  Since $\pi = \BP_t\pi$, \cref{f:bp-unif} gives $\pi(\{\rho\})\ge (1-t)e^{-\gamma}$.
  For some $\sigma \in \sP^2_*([q])$,
  \begin{align*}
    \pi
    &= (1-t)e^{-\gamma}\pi_0 + \lt(1 - (1-t)e^{-\gamma}\rt)\sigma \\
    &\preceq (1-t)e^{-\gamma}\pi_0 + \lt(1 - (1-t)e^{-\gamma}\rt) \pi_1 \\
    &\preceq (1-r) \pi_0 + r \pi_1 \\
    &\preceq (1-r) \BP_0 \varphi + r \pi_1
    = \varphi. \qedhere
  \end{align*}
\end{proof}

\subsection{Suboptimality of free fixed point before a jump}

Recall from \cref{l:free-known-properties} that $t\mapsto \pi_\free(t)$ is left-continuous.
The main result of this section is the following proposition, which formalizes the intuition that,
if $\pi_\free(r) \neq \pi_\free(r+)$ (hence $r$ is a discontinuity point),
then $\pi_\free(r)$ is not a global maximizer of the Bethe free energy $\sB_r$.
\begin{proposition}\label{p:suboptimality}
  Let $0\le t < r < 1$, and let $\varphi_* \in \sP^2_*([q])$ satisfy $\BP_t \varphi_* = \varphi_*$.
  Suppose $\varphi_* \not\preceq \pi_\free(r)$ and $\varphi_* \preceq \pi_\free(r+)$.
  Then $\pi_\free(r)$ is not a global maximizer of $\sB_r$.
\end{proposition}
\begin{remark}
   The extra assumption $\varphi_* \not\preceq \pi_\free(r)$ and $\varphi_* \preceq \pi_\free(r+)$ should not be necessary; we expect $\pi_\free(r) \neq \pi_\free(r+)$ alone implies $\pi_\free(r)$ is not a global maximizer of $\sB_r$.
  The current formulation suffices for the proof of \cref{t:reconstruction-implies-free-suboptimal}, as we will construct $r$ satisfying these extra assumptions.
\end{remark}

Before proving \cref{p:suboptimality}, we need to state a few preliminary results.
Recall the definition of $\Phi(\pi,\varphi) $ from \eqref{e:phi-definition}
as well as its directional derivative in \cref{p:bethe-first-variation}.
\begin{lemma}\label{l:phi-mixed}
  For any $\pi, \pi', \varphi, \varphi' \in \sP^2_*([q])$ with $\pi \preceq \varphi$, $\pi' \preceq \varphi'$, we have
  \[
    \Phi(\varphi - \pi, \varphi' - \pi') \ge 0.
  \]
\end{lemma}
\begin{proof}
  Couple $\nu \sim \pi$ and $\chi \sim \varphi$ as in \cref{d:blackwell}, and similarly couple $\nu' \sim \pi'$ and $\chi' \sim \varphi'$, such that $(\nu,\chi)$ and $(\nu',\chi')$ are independent.
  Let $Q$ be the joint law of $(\nu,\chi,\nu',\chi')$ and $\hat Q$ be the law where $\de \hat Q / \de Q = (\chi^\top \psi \chi')/\opsi$.
  Then by direct calculation
  \[
    \Phi(\varphi - \pi, \varphi' - \pi')
    =\opsi I_{\hat Q}(\chi;\chi'\mid\nu,\nu') \ge 0,
  \]
  where $I_{\hat Q}$ denotes conditional mutual information.
\end{proof}

\begin{fact}\label{f:linalg}
  Let $J = \vone\vone^\top$.
  Then $J - \psi \succeq 0$, and for all $\nu \in \sP([q])$, $\nu^\top (J - \psi) \nu \in [0,1]$.
\end{fact}
\begin{proof}
  Note that $\vone$ is an eigenvector of $J - \psi$, with
  \[
    \vone^\top (J - \psi) \vone
    = q^2 - \sum_{x,y \in [q]} \psi(x,y)
    \ge 0
  \]
  because $\psi(x,y) \in [0,1]$.
  The remaining eigenvalues of $J - \psi$ are positive by the 
  assumption $v^\top \psi v < 0$ for all $v\perp\vone$.
  Also, for $\nu\in\sP([q])$,
  \[
    \nu^\top (J - \psi) \nu
    = 1 - \nu^\top \psi \nu \in [0,1]. \qedhere
  \]
\end{proof}

\begin{lemma}\label{l:bp-ascent}
  Suppose $t\in[0,1]$, $\pi \in\sP^2_*([q])$, and $\pi \preceq \BP_t\pi$.
  Then
  \begin{equation}\label{e:bp-ascent}
    \sB_t(\BP_t\pi)-\sB_t(\pi)
    \ge \fr{\gamma}{2\opsi}\Phi(\BP_t\pi-\pi,\BP_t\pi-\pi).
  \end{equation}
  Moreover, if $\pi \neq \BP_t\pi$, then $\Phi(\BP_t\pi-\pi,\BP_t\pi-\pi) > 0$.
\end{lemma}
\begin{proof}
  For $z\in [0,1]$, define
  \begin{align*}
    \pi(z) &= \pi + z\eta, & 
    \eta &= \BP_t\pi - \pi.
  \end{align*}
  Then $[0,1] \ni z \mapsto \pi(z)$ is increasing, and $\BP_t \pi(z) \succeq \BP_t \pi(0) = \BP_t \pi$.
  \cref{p:bethe-first-variation} and \cref{l:phi-mixed} imply
  \begin{align*}
    \fr{\de}{\de z} \sB_t(\pi(z))
    &= \fr{\gamma}{\opsi} \Phi\lt(
      \eta, \BP_t \pi(z) - \pi(z)
    \rt) \\
    &= \fr{\gamma}{\opsi} \Phi\lt(
      \eta, \BP_t\pi(z) - \BP_t\pi + (1-z)\eta
    \rt)
    \ge \fr{\gamma}{\opsi}(1-z)\Phi(\eta,\eta).
  \end{align*}
  Integration over $z\in[0,1]$ proves Eq.~\eqref{e:bp-ascent}.

  We are left with the task of proving that $\pi \neq \BP_t\pi$
  implies $\Phi(\BP_t\pi-\pi,\BP_t\pi-\pi) > 0$.
  For $a\in [0,1]$ we have the uniformly convergent expansion
  \[
    \Lambda(a) = a - 1 + \sum_{\ell=2}^\infty \fr{(1-a)^\ell}{\ell(\ell-1)}.
  \]
  Let $\Xi = (J - \psi)^{1/2}$ be the PSD square root, which is well defined by \cref{f:linalg}.
  By this fact, $\|\Xi \nu\|^2 \le 1$ for all $\nu \in \sP([q])$.
  Thus, for $\eta = \BP_t \pi - \pi$ as above,
  \[
    \Phi(\eta,\eta)
    = \sum_{\ell=2}^\infty \fr{1}{\ell(\ell-1)}
    \lt\|\int (\Xi \nu)^{\otimes\ell} \,\eta(\de\nu)\rt\|_2^2.
  \]
  If this is zero, then
  \[
    \int (\Xi \nu)^{\otimes\ell} \,\eta(\de\nu) = 0
  \]
  for all $\ell \ge 2$.
  Together with the zero mass and zero first moment of $\eta$, this implies that all the moments of
   $\Xi\nu$ vanish, and hence $\Xi_\#\eta=0$, since $\Xi_\#\eta$
   is supported on a compact domain.
  Since $\Xi$ is injective on the simplex, $\eta=0$.
\end{proof}
\begin{lemma}\label{l:h-continuity}
  Recall the definition of  $\sG$ from Eq.~\eqref{e:g-definition}.
  For any fixed $\varphi_* \in \sP^2_*([q])$, the function
  \begin{equation}\label{e:h}
    h(\pi) = \inf_{g\in\sG} \lt\{
      \int g\,\de\varphi_*
      - \int g\,\de\pi
    \rt\}
  \end{equation}
  is continuous on 
  \begin{equation}\label{e:cK}
    \cK = \lt\{ 
      \BP_s \pi : s\in [0,1], \pi \in \sP^2_*([q])
    \rt\}.
  \end{equation}
\end{lemma}
\begin{proof}
  Let $\pi_i \Rightarrow \pi$ in $\cK$.
  By definition of $\cK$, we can express $\pi_i = \BP_{s_i} \varphi_i$.
  We can pass to a subsequence with $s_i \rightarrow s$, $\varphi_i \Rightarrow \varphi$.
  By continuity of BP, $\BP_s \varphi = \pi$.
  Then,
  \begin{align*}
    |h(\pi_i)-h(\pi)|
    &\le \sup_{g\in\sG} \lt|\int g\,\de\pi_i-\int g\,\de\pi\rt| \\
    &= \sup_{g\in\sG} \lt|
      (1-s_i) \int g(\nu) \,(\BP_0 \varphi_i)(\de \nu)
      - (1-s) \int g(\nu) \,(\BP_0 \varphi)(\de \nu)
    \rt| \\
    &\le q|s_i - s| + (1-s) \sup_{g\in\sG} \lt|
      \int g(\nu) \,(\BP_0 \varphi_i)(\de \nu)
      - \int g(\nu) \,(\BP_0 \varphi)(\de \nu)
    \rt|
  \end{align*}
  Let $\bbE_i$ and $\bbE$ denote expectation with respect to $(D, Z, \widehat\nu)$ as in \cref{d:bp} with the $\nu_1,\ldots,\nu_D$ sampled from $\varphi_i$ and $\varphi$, respectively.
  Thus
  \[
    \lt|
      \int g(\nu) \,(\BP_0 \varphi_i)(\de \nu)
      - \int g(\nu) \,(\BP_0 \varphi)(\de \nu)
    \rt|
    = \lt|
      \bbE_i \lt[\fr{Z}{q\opsi^D} g(\widehat\nu)\rt]
      - \bbE \lt[\fr{Z}{q\opsi^D} g(\widehat\nu)\rt]
    \rt|.
  \]
  Note that under either $\bbE_i$ or $\bbE$, $D \sim \Pois(\gamma)$ and $\bbE[\fr{Z}{q\opsi^D} | D] = 1$.
  Fix a large $L > 0$, and let $o_L(1)$ denote a term vanishing as $L\to\infty$.
  Then
  \[
    \bbE \lt[\fr{Z}{q\opsi^D} g(\widehat\nu) \bone\{D > L\} \rt]
    \le q \bbE \lt[\fr{Z}{q\opsi^D} \bone\{D > L\} \rt]
    = q \bbP(D > L)
    = o_L(1),
  \]
  The same estimate holds with $\bbE_i$ in place of $\bbE$.
  So,
  \begin{equation}\label{e:truncated-expectations}
    \lt|
      \bbE_i \lt[\fr{Z}{q\opsi^D} g(\widehat\nu)\rt]
      - \bbE \lt[\fr{Z}{q\opsi^D} g(\widehat\nu)\rt]
    \rt|
    \le \lt|
      \bbE_i \lt[\fr{Z}{q\opsi^D} g(\widehat\nu) \bone\{D \le L\}\rt]
      - \bbE \lt[\fr{Z}{q\opsi^D} g(\widehat\nu) \bone\{D \le L\}\rt]
    \rt| + o_L(1).
  \end{equation}
  Set $\psi_{\min} = \min_{x,y}\psi(x,y) > 0$.
  In \cref{d:bp}, $\widehat\nu(x) \ge \psi_{\min}^D/q$ for every $x$.
  On the event $D \le L$, $\widehat\nu$ lies in
  \[
    \Delta_L = \lt\{
      \nu \in \sP([q]) : \min_{x\in [q]} \nu(x) \ge \psi_{\min}^L / q
    \rt\},
  \]
  which is a compact subset of the interior of $\sP([q])$.
  Since the functions $g\in \sG$ are concave with values in $[0,q]$, they are uniformly equicontinuous on $\Delta_L$.
  Thus, for fixed $L$, weak convergence of $\varphi_i$ to $\varphi$ and continuity of the BP update imply convergence of the right-hand side expectations in \eqref{e:truncated-expectations}, uniformly over $g\in\sG$.
  Combining the above inequalities shows
  \[
    \limsup_{i\to\infty} |h(\pi_i) - h(\pi)| = o_L(1).
  \]
  Sending $L\to\infty$ after $i\to\infty$ concludes the proof.
\end{proof}
\begin{proof}[Proof of \cref{p:suboptimality}]
  Define $h$ as in \eqref{e:h}, with $r, \varphi_*$ provided by the current proposition.
  Then $h(\pi) \ge 0$ if and only if $\varphi_* \preceq \pi$
  (indeed, it is sufficient to check the condition of \cref{d:blackwell} 
  for test functions in $\sG$ by 
  subtracting the affine interpolation at the vertices and normalizing at $\rho$).
  By hypothesis, $h(\pi_\free(r)) < 0$.

  Suppose for contradiction that $\pi_\free(r)$ globally maximizes $\sB_r$.
  Choose a sequence $s_i \downarrow r$ with $r < s_i < 1$.
  Fix some $i$ and consider the sequence $((\BP_{s_i})^k \pi_\free(r) : k\ge 0)$, whose elements all lie in $\cK$ defined in \eqref{e:cK}.
  Since $\pi_\free(r) \preceq \pi_\free(s_i)$ and $\pi_\free(s_i)$ is the Blackwell-minimal fixed point of $\BP_{s_i}$, this sequence is increasing with limit $\pi_\free(s_i)$.

  Since $\pi_\free(s_i) \succeq \pi_\free(r+) \succeq \varphi_*$, \cref{p:domination} gives
  \[
    h(\pi_\free(s_i)) \ge (s_i - t) e^{-\gamma} \ge (r-t) e^{-\gamma} \equiv \lambda.
  \]
  Since $h$ is continuous on $\cK$, $h((\BP_{s_i})^k \pi_\free(r)) \ge \lambda/2$ for sufficiently large $k$.
  Let $k_i \ge 0$ be the first index $k$ such that this holds.
  Since $h(\pi_\free(r)) < 0$, we have $k_i \ge 1$.
  Thus we can define
  \begin{align*}
    \pi_i &= (\BP_{s_i})^{k_i - 1} \pi_\free(r), &
    \varphi_i &= (\BP_{s_i})^{k_i} \pi_\free(r),
  \end{align*}
  so that $\pi_i \preceq \varphi_i$ and
  \begin{equation}\label{e:crossing}
    h(\pi_i) \le \lambda / 2 \le h(\varphi_i).
  \end{equation}
  By \cref{l:bp-ascent},
  \[
    0 \le \fr{\gamma}{2\opsi} \Phi(\varphi_i-\pi_i, \varphi_i-\pi_i)
    \le \sB_{s_i}(\varphi_i)-\sB_{s_i}(\pi_i)
    \le \max_{\pi \in \sP^2_*([q])} \sB_{s_i}(\pi) - \sB_{s_i}(\pi_\free(r)).
  \]
  Since $\pi_\free(r)$ maximizes $\sB_r$, by \cref{f:bethe-free-energy-difference}, the right-hand side tends to $0$ as $s_i \downarrow r$.
  By passing to a subsequence we can find $\pi, \varphi \in \sP^2_*([q])$ such that 
  \begin{align*}
    \pi_i &\Rightarrow \pi, & 
    \varphi_i &\Rightarrow \varphi, &
    \varphi &= \BP_r \pi.
  \end{align*}
  Then $\Phi(\varphi-\pi, \varphi-\pi) = 0$.
  The last assertion of \cref{l:bp-ascent} implies $\pi=\varphi$, so $\pi = \BP_r\pi$.

  By continuity of $h$ and \eqref{e:crossing}, we have $h(\pi) = \lambda/2 > 0$.
  Thus $\varphi_* \preceq \pi$, and \cref{p:domination} gives
  \[
    h(\pi) \ge (r-t)e^{-\gamma} = \lambda,
  \]
  a contradiction.
\end{proof}

\subsection{Completing the proof of \cref{t:reconstruction-implies-free-suboptimal}}

  Define 
  \[
    \cI = \{s \in (t,1) : \pi_\free(s) \succeq \pi_\known(t) \}.
  \]
  By \cref{l:domination-before-1}, $\cI$ is nonempty.
  Thus $r = \inf(\cI)$ is well-defined and $r\leq1-(1-t)e^{-\gamma}<1$.
  Further, since $s\mapsto\pi_\free(s)$ is increasing, either  $\cI=(r,1)$ or $\cI=[r,1)$.

  We first claim that $r>t$.
  If $r=t$, then the assumption that $t$ is a right-continuity point of $\pi_\free$ implies $\pi_\free(t) \succeq \pi_\known(t)$, which contradicts that $\pi_\free(t) \neq \pi_\known(t)$.
  Next, by definition of $r$,
  \begin{equation*}
    \pi_\free(r+) \succeq \pi_\known(t).
  \end{equation*}
  We claim that $\cI=(r,1)$, i.e.,
  \begin{equation}\label{e:jump-before}
    \pi_\free(r) \not\succeq \pi_\known(t).
  \end{equation}
  Suppose for contradiction that $\pi_\free(r) \succeq \pi_\known(t)$.
  Then \cref{p:domination} implies that
  \[
    \inf_{g\in \sG} \lt\{\int g \,\de \pi_\known(t) - \int g \,\de \pi_\free(r)\rt\} \ge (r - t) e^{-\gamma}.
  \]
  Left-continuity of $\pi_\free$ and \cref{l:h-continuity} imply that for sufficiently small $\eps > 0$,
  \[
    \inf_{g\in \sG} \lt\{\int g \,\de \pi_\known(t) - \int g \,\de \pi_\free(r-\eps)\rt\} \ge (r - t) e^{-\gamma} - o_\eps(1) > 0
  \]
  where $o_\eps(1)$ denotes a quantity tending to $0$ as $\eps \downarrow 0$.
  This implies $\pi_\free(r-\eps) \succeq \pi_\known(t)$, contradicting the minimality of $r$.
  This proves Eq.~\eqref{e:jump-before} and in particular $r$ is a discontinuity point of 
  $\pi_\free$.

  Since $r < 1$, we can apply \cref{p:suboptimality} with $\varphi_* = \pi_\known(t)$.
  This directly implies that
  \[
    \max_{\pi \in \sP^2_*([q])} \sB_r(\pi) - \sB_r(\pi_\free(r)) > 0.
  \]
  By joint continuity of $(r,\pi) \mapsto \sB_r(\pi)$ and left-continuity of $r\mapsto \pi_\free(r)$, there exists $\eta > 0$ such that the same inequality holds for any $s\in (r - \eta, r]$ in place of $r$.

\subsection*{Acknowledgments}
BH was supported by a Stanford Science Fellowship and a NSF Mathematical Sciences Postdoctoral Research Fellowship.
RL was partially supported by a Hertz Fellowship and a PD Soros Fellowship.
AM was partially supported by the NSF Awards MFAI-2501597 and MFAI-2601871,
as well as the ONR award N000142612467.

\subsection*{Statement of AI use}

Claude and GPT were used as auxiliary tools to help with the writing process for this manuscript.
The proof of \cref{t:reconstruction-implies-free-suboptimal} was obtained by GPT-6.1,
and revised by the authors, who take full responsibility.

\bibliographystyle{alpha}

\newcommand{\etalchar}[1]{$^{#1}$}

\appendix

\section{Auxiliary proofs for Theorem \ref{thm:success}}

\subsection{Proof of Lemma \ref{lemma:1}}
\label{sec:ProofLemma1}

Write $\mu^\leq=\mu_{G^\leq}$, $\mu^\geq=\mu_{G^>}(x_{\dBall_r}\in\, \cdot\,)$, and $\tau=\norm{\mu^\geq-\rho_{0,\dBall_r}}_\TV$; note $Z_{G^\leq},Z_{G^>}>0$ by \cref{fact:restriction}, so all measures are defined.

    The edge sets of $G^\leq$ and $G^>$ partition $E$, and for every $x\in[q]^V$,
    \[ w_G(x) = w_{G^\leq}\paren{x_{\Ball(r,\ell)}}\cdot w_{G^>}\paren{x_{V^>}}, \]
    where $V^>=\set{v:\dist(r,v)\geq\ell}$ and $\Ball(r,\ell)\cap V^>=\dBall_r$.
    Write $B=\Ball(r,\ell)$. For a probability distribution $g$ on $[q]^{\dBall_r}$, define the probability distribution on $[q]^B$
    \[ \nu_g(a_B) = \frac{\mu^\leq(x_B=a_B)g(a_{\dBall_r})}{\displaystyle\sum_{a'_B}\mu^\leq(x_B=a'_B)g(a'_{\dBall_r})}, \]
    whenever the denominator is positive, where $a_{\dBall_r}$ denotes the restriction of $a_B$ to $\dBall_r$.
    Summing the weight factorization over spins outside $B$ shows
    \[ \mu_G(x_B\in\, \cdot\,) = \nu_{\mu^\geq}, \qquad \mu_{G^\leq}(x_B\in\, \cdot\,) = \nu_{\rho_{0,\dBall_r}}. \]
    The first denominator is $Z_G/(Z_{G^\leq}Z_{G^>})>0$, and the second is $q^{-|\dBall_r|}>0$.

    For $A\subseteq[q]^B$, let
    \[ h_A(a_{\dBall_r}) = \mu^\leq\paren{x_B\in A,x_{\dBall_r}=a_{\dBall_r}} \in [0,1], \]
    and write $N_g(A)=\sum_{a_{\dBall_r}}h_A(a_{\dBall_r})g(a_{\dBall_r})$, so that $\nu_g(A)=N_g(A)/N_g([q]^B)$.
    Since $h_A$ takes values in $[0,1]$,
    \[ \abs{N_{\mu^\geq}(A)-N_{\rho_{0,\dBall_r}}(A)} = \abs{\sum_{a_{\dBall_r}}\paren{h_A(a_{\dBall_r})-\tfrac12}\paren{\mu^\geq-\rho_{0,\dBall_r}}(a_{\dBall_r})} \leq \frac12\norm{\mu^\geq-\rho_{0,\dBall_r}}_1 = \tau. \]
    Set $b=N_{\mu^\geq}([q]^B)$ and $b'=N_{\rho_{0,\dBall_r}}([q]^B)=q^{-\abs{\dBall_r}}$.
    If $\tau>b'/2$, then $4q^{\abs{\dBall_r}}\tau>2$, so the claimed bound
    follows from the fact that total variation distance is at most $1$.
    We may therefore assume $\tau\leq b'/2$, in which case the preceding bound gives
    \[ \abs{b-b'}\leq\tau\leq b'/2, \]
    so $b\geq b'/2$.
    Therefore, for every $A$,
    \begin{align*}
        \abs{\nu_{\mu^\geq}(A)-\nu_{\rho_{0,\dBall_r}}(A)}
        &= \abs{\frac{N_{\mu^\geq}(A)}{b}-\frac{N_{\rho_{0,\dBall_r}}(A)}{b'}}
        \leq \frac{\abs{N_{\mu^\geq}(A)-N_{\rho_{0,\dBall_r}}(A)}}{b}+\frac{N_{\rho_{0,\dBall_r}}(A)}{b'}\cdot\frac{\abs{b-b'}}{b}
        \\ &\leq \frac{2\tau}{b'} + 1\cdot\frac{2\tau}{b'}
        = 4q^{\abs{\dBall_r}}\tau,
    \end{align*}
    using $N_{\rho_{0,\dBall_r}}(A)/b'=\nu_{\rho_{0,\dBall_r}}(A)\leq1$.
    Taking the supremum over $A$ yields the claim.

\end{document}